\documentclass[a4paper,12pt,final]{amsart}
\usepackage{times,a4wide,mathrsfs,amssymb,amsmath,amsthm,enumerate,xypic,tikzsymbols,dsfont,textcomp}

\usepackage{hyperref}

\newcommand{\C}{\mathbb{C}}

\newcommand{\QQ}{\mathbb{Q}}

\newcommand{\PP}{\mathbb{P}}

\newcommand{\A}{\operatorname{A}}
\newcommand{\B}{\operatorname B}
\newcommand{\OO}{\mathcal O}

\newcommand{\XX}{\mathcal X}

\newcommand{\MM}{\mathcal M}
\newcommand{\FF}{\mathcal F}

\newcommand{\CH}{\operatorname{CH}}

\newcommand{\GDA}{\operatorname{GDA}}
\newcommand{\GDB}{\operatorname{GDB}}
\newcommand{\Gr}{\operatorname{Gr}}

\newcommand{\YY}{\mathcal Y}

\newcommand{\ZZZ}{\mathcal Z}

\newcommand{\im}{\operatorname{Im}}
\newcommand{\rom}{\romannumeral}

\newcommand{\one}{\mathds{1}}

\newtheorem{theorem}{Theorem}[section]
\newtheorem{claim}[theorem]{Claim}
\newtheorem{lemma}[theorem]{Lemma}
\newtheorem{corollary}[theorem]{Corollary}
\newtheorem{proposition}[theorem]{Proposition}
\newtheorem{conjecture}[theorem]{Conjecture}

\theoremstyle{definition}

\newtheorem{convention}{Conventions}

\newtheorem{remark}[theorem]{Remark}
\newtheorem{definition}[theorem]{Definition}
\newtheorem{question}[theorem]{Question}
\newtheorem{notation}[theorem]{Notation}

\newtheorem{nonumbering}{Theorem}

\newtheorem{nonumberingc}{Corollary}

\newtheorem{nonumberingt}{Acknowledgements}

\begin{document}

	\author[Robert Laterveer]
	{Robert Laterveer}
	\address{Institut de Recherche Math\'ematique Avanc\'ee,
		CNRS -- Universit\'e 
		de Strasbourg,\
		7 Rue Ren\'e Des\-car\-tes, 67084 Strasbourg CEDEX,
		FRANCE.}
	\email{robert.laterveer@math.unistra.fr}

	\title[GFC for double EPW sextics]{On the generalized Franchetta conjecture for double EPW sextics}	
	
	\begin{abstract} We prove the generalized Franchetta conjecture in codimension 3 and 4 for double EPW sextics. That is, the subgroups of generically defined cycles inside the Chow groups of codimension 3 and 4 inject into cohomology. In particular this provides a new proof of Ferretti's result stating that the Beauville--Voisin conjecture holds true for double EPW sextics of Picard number 1.
	
As a by-product of the argument, we exhibit an explicit 
2-cycle on the square of a very general Gushel--Mukai fourfold 
that is algebraically trivial but not rationally trivial. This implies that the very general Gushel--Mukai fourfold does not admit a generically defined Chow--K\"unneth decomposition that is multiplicative (in the sense of Shen--Vial).	
	\end{abstract}

	
		
	\maketitle
	
	\section*{Introduction}
	
This note is about Chow groups $\A^\ast(X):=\CH^\ast(X)\otimes\QQ$ of complex projective hyper-K\"ahler varieties.
An interesting conjecture in this context is the so-called
``generalized Franchetta conjecture'', which concerns algebraic cycles that are ``generically defined'' in a family \cite{BeLi}, \cite{FLV}, \cite{FLV3}. Given a family of smooth projective varieties $\XX\to B$ with fiber $X=X_b$, $b\in B$, by definition
the subgroup of generically defined cycles of $X$ (with respect to the base $B$) is
   \[ \GDA^\ast_B(X):= \im	\bigl( \A^\ast(\XX)\to \A^\ast(X)\bigr) \ .\]
   

The generalized Franchetta conjecture can be stated as follows:
		
	\begin{conjecture}\label{gfc} Let $\MM$ be the moduli stack of a locally complete family of hyper-K\"ahler varieties, and let $\XX\to\MM$ be the universal family. For any fiber
	$X=X_m$, $m\in\MM$, the composition of inclusion and cycle class map 
	  \[   \GDA^\ast_{\MM}(X)\ \subset\ \A^\ast(X) \   \rightarrow  \ H^\ast(X,\QQ)\ \]	
	  is injective.
		\end{conjecture}
			
	This conjecture is interesting because many algebraic cycles one encounters in practice (such as the hyperplane class, the diagonal, or the Chern classes of the tangent bundle)
	are generically defined. In particular, Conjecture \ref{gfc} implies the Beauville--Voisin conjecture for hyper-K\"ahler varieties with Picard number 1 (that is, the $\QQ$-subalgebra of the Chow ring generated by divisors and Chern classes injects into cohomology).
	
	Conjecture \ref{gfc} is known to hold for Fano varieties of lines in cubic fourfolds (and their second power), and for Lehn--Lehn--Sorger--van Straten eightfolds \cite{FLV}, \cite{FLV3}.
	The main aim of this note is to prove Conjecture \ref{gfc} for another locally complete family of hyper-K\"ahler fourfolds, that of {\em double EPW sextics}.
	While I have not fully succeeded in attaining this aim, I can prove the following:
		
	\begin{nonumbering}[=Theorem \ref{main}] Let $\MM_{EPW}$ be the moduli stack of double EPW sextics, and let
	$X$ be a double EPW sextic. The cycle class map induces injective maps
	  \[ \GDA^i_{\MM_{EPW}}(X)\ \ \hookrightarrow\ H^{2i}(X,\QQ) \ \ \hbox{for\ $i>2$\ .}\]
	  \end{nonumbering}
	  
	To settle the remaining case of codimension 2, there are two relations that remain to be proven, 
	cf. Remark \ref{GDA2} below. 
	
	As a consequence of Theorem \ref{main}, we obtain a new proof of a result of Ferretti \cite{Fe}:
	
	\begin{nonumberingc}[=Corollary \ref{corFer}] Let $X$ be a double EPW sextic. Let $h\in\A^1(X)$ and $c_j(X)\in\A^j(X)$ denote the primitive polarization resp. the Chern classes of the tangent bundle of $X$. The cycle class map induces injective maps
	\[  \bigl\langle h, c_j(X) \bigr\rangle\ \ \hookrightarrow\ H^\ast(X,\QQ)\ \]
	(where the left-hand side denotes the $\QQ$-subalgebra of $\A^\ast(X)$ generated by $h$ and the $c_j(X)$).
	\end{nonumberingc}  
	
	The proof given here is different in spirit from Ferretti's work: we prove this using the Iliev--Manivel interpretation of double EPW sextics in terms of conics contained in Gushel--Mukai fourfolds \cite{IM} (this construction was not available at the time Ferretti was working).
		
Using the Iliev--Manivel construction entails working with the universal family $\XX\to\MM_{GM}$ of double EPW sextics over the moduli space of Gushel--Mukai varieties, rather than working directly with $\XX\to\MM_{EPW}$. This constitutes an important difference, and actually the generically defined cycles for these two families turn out to be different: we
find that in general there is a strict inclusion
   \[   \GDA^4_{\MM_{EPW}}(X) \ \subsetneqq\ \GDA^4_{\MM_{GM}}(X)\ ,	\]
   and so $\GDA^4_{\MM_{GM}}(X)$ does {\em not\/} always inject into cohomology (Remark \ref{diff}). This observation has the following consequence:	
		
	\begin{nonumberingc}[=Corollary \ref{cor4}] Let $\YY\to\MM_{GM}$ be the universal family of Gushel--Mukai fourfolds over the moduli space, and let $\YY^{2/\MM_{GM}}\to\MM_{GM}$ denote the relative square. The family  $\YY^{2/\MM_{GM}}\to\MM_{GM}$ fails the Franchetta property. That is, for the very general Gushel--Mukai fourfold $Y$ the map
	\[  \GDA^\ast_{\MM_{GM}}(Y\times Y)\ \to\ H^\ast(Y\times Y,\QQ) \]
	is {\em not\/} injective.
	\end{nonumberingc}
	
To prove Corollary \ref{cor4}, we exhibit an explicit cycle on the square of a very general Gushel--Mukai fourfold that is homologically trivial (and in fact even algebraically trivial) but non-zero in $\A^\ast(Y\times Y)$. Only few explicit examples of this kind are known (the most famous ones are the Faber--Pandharipande cycle on the square of a very general curve of genus at least 4 \cite{GG}, \cite{Yin0}, and the Ceresa cycle in the Jacobian of a very general curve of genus at least 3 \cite{Cer}), and so it seems interesting to add new examples to the list. 

Another unexpected consequence concerns {\em multiplicative Chow--K\"unneth decompositions} (this is a concept defined by Shen--Vial in the course of their work on Chow rings of certain hyper-K\"ahler fourfolds \cite{SV}; the concept is inspired by Beauville's ``splitting property conjecture'' \cite{Beau3}, as well as by the particular structure of the Chow rings of abelian varieties \cite{Beau} and of K3 surfaces \cite{BV}).
	
\begin{nonumberingc}[=Corollary \ref{nomck4}] Let $Y$ be a very general Gushel--Mukai fourfold, and let $\{\pi^j_Y\}$ be a Chow--K\"unneth decomposition that is generically defined (with respect to $\MM_{GM}$). Then 	$\{\pi^j_Y\}$ is {\em not\/} a multiplicative Chow--K\"unneth decomposition, in the sense of Shen--Vial \cite{SV}.
\end{nonumberingc} 

This consequence is quite surprising, at least to me. Indeed, in earlier work \cite[Conjecture 1.4]{44}, \cite[Section 1.2]{FLV2}, based on the analogy with cubic fourfolds and the link with hyper-K\"ahler varieties, we had optimistically speculated that Fano varieties of K3 type (such as Gushel--Mukai fourfolds and sixfolds) should have a multiplicative Chow--K\"unneth decomposition. Corollary \ref{nomck4} provides the first counterexamples to this naive and overly optimistic speculation. 
			
Corollary \ref{nomck4} raises a new question:

\begin{question} Let $Y$ be either a Gushel--Mukai sixfold, or a special Gushel--Mukai fourfold. Is the ``canonical'' Chow-K\"unneth decomposition for $Y$  a multiplicative Chow--K\"unneth decomposition ?
\end{question}


	\vskip0.6cm
	
	\begin{convention} 
		In this note, the word {\sl variety\/} will refer to an integral scheme of finite type over $\C$. For a variety $X$,
		$\A_j(X)$ will denote the Chow group of $j$-dimensional algebraic cycles on
		$X$ 
		with $\QQ$-coefficients.
		For $X$ smooth of dimension $n$ the notations $\A_j(X)$ and $\A^{n-j}(X)$ will
		be
		used interchangeably. 
		We will write $H^j(X,\QQ)$ to indicate singular cohomology $H^j(X(\C),\QQ)$.
		The notation
		$\A^j_{hom}(X)$ will be used to indicate the subgroups of 
		homologically trivial cycles.
			
		The contravariant category of Chow motives (i.e., pure motives with respect to rational equivalence with $\QQ$-coefficients as in \cite{Sc}, \cite{MNP}) will be denoted 
$\MM_{\rm rat}$.
		
		We will write $V=V^+\oplus V^-$ for the eigenspace decomposition of an involution
		acting on a vector space $V$. 
	\end{convention}

 \section{Double EPW sextics and Gushel--Mukai varieties}
 
  \subsection{Double EPW sextics: original construction}
 
 As the appellation suggests, double EPW sextics are double covers of certain sextic hypersurfaces.
	
	\begin{definition}[Eisenbud--Popescu--Walter \cite{EPW}] 
		Let $A\subset \wedge^3 \C^6$ be a subspace which
		is Lagrangian with respect to the symplectic form on $\wedge^3 \C^6$ given by
		the wedge product. The {\em EPW sextic associated to $A$\/} is
		\[ Z_A:= \Bigl\{  [v]\in \PP(\C^6)\ \vert\ \dim \bigl( A\cap ( v\wedge
		\wedge^2 \C^6)\bigr) \ge 1\Bigr\}\ \ \subset \PP(\C^6)\  .\]
		An {\em EPW sextic\/} is a hypersurface $Z_A$ for some $A\subset \wedge^3 \C^6$
		Lagrangian.
	\end{definition}

	\begin{theorem}[O'Grady]
		Let $Z$ be an EPW sextic such that the singular locus $S:=\hbox{Sing}(Z)$ is a
		smooth irreducible surface. Let 
		  \[ f\colon\ X\ \to\  Z\] 
		  be the double cover branched over
		$S$. Then $X$
		is a smooth hyper-K\"ahler fourfold of K3$^{[2]}$-type (a so-called {\em double
			EPW sextic}), 
		and the class 
		  \[h:=f^*c_1(O_Z(1))\ \ \in \ A^1(X)\]
		  defines a polarization of square
		$2$ for the Beauville--Bogomolov form.
		Double EPW sextics form a $20$-dimensional locally complete family.
			\end{theorem}
	
	\begin{proof} 
		This is \cite[Theorem 1.1(2)]{OG2}. We remark that the hypothesis on
		$\hbox{Sing}(Z)$ is satisfied by a general EPW sextic (more precisely, it
		suffices that the Lagrangian subspace $A$ be in $\hbox{LG}(\wedge^3 V)^0$, which
		is a certain open dense subset of $\hbox{LG}(\wedge^3 V)$ defined in
		\cite[Section 2]{OG2}). Letting $A$ vary in $\hbox{LG}(\wedge^3 V)^0$, one
		obtains a locally complete family with $20$ moduli (as observed in
		\cite[Introduction]{OG2}).		
	\end{proof}

  \subsection{The Iliev--Manivel construction}
  
  As recalled in this subsection, the general double EPW sextic can alternatively be constructed in terms of conics on a Gushel--Mukai fourfold. This construction will be central to the argument of this note.
  
  \begin{definition} An {\em ordinary Gushel--Mukai fourfold\/} is a smooth dimensionally transverse complete intersection
    \[ Y:= \Gr(2,5)\cap H\cap Q\ \ \ \subset\ \PP^9\ ,\]
    where $\Gr(2,5)$ is the Grassmannian of 2-dimensional subspaces of a fixed 5-dimensional complex vector space and $H, Q$ are a hyperplane resp. a quadric with respect to the Pl\"ucker embedding.
    
    A {\em special Gushel--Mukai fourfold\/} is a smooth dimensionally transverse complete intersection 
     \[ Y:= C\Gr(2,5)\cap H_1\cap H_2\cap Q\ \ \ \subset\ \PP^{10}\ ,\]
     where $C\Gr(2,5)$ is the cone over $\Gr(2,5)$, $H_1,H_2$ are hyperplane sections that contain the vertex of $C\Gr(2,5)$ and $Q$ is a quadric.
      \end{definition}
    
   \begin{definition} Let $n\in\{1,2,3,4,5,6\}$. A Gushel--Mukai $n$-fold is a smooth dimensionally transverse complete intersection
        \[ Y:= C\Gr(2,5)\cap H_1\cap \cdots \cap H_{6-n}\cap  Q\ \ \ \subset\ \PP^{10}\ ,\]
        where the $H_i$ are hyperplane sections and $Q$ is a quadric.
        It is ordinary if the linear space $\cap_i H_i$ does not contain the vertex of the cone $C\Gr(2,5)$, and special otherwise.
   \end{definition} 
   
   \begin{remark}
   An ordinary Gushel--Mukai $n$-fold is (isomorphic to) a complete intersection 
     \[\Gr(2,5)\cap  H_1\cap \cdots \cap H_{5-n}\cap  Q\] 
     (so the two definitions above are consistent for $n=4$). A special Gushel--Mukai variety is (isomorphic to) a double cover of a complete intersection $\Gr(2,5)\cap  H_1\cap \cdots \cap H_{6-n}$  branched along an ordinary Gushel--Mukai $(n-1)$-fold.
     
Gushel--Mukai varieties have been studied in depth by Debarre--Iliev--Manivel \cite{DIM}, \cite{DIM2} and by
    Debarre--Kuznetsov \cite{Deb}, \cite{DK}, \cite{DK2}, \cite{DK3}, \cite{DK4}, \cite{DK5}.
    \end{remark}

    \begin{notation} Let $F(\Gr)$ denote the Hilbert scheme parametrizing conics contained in $\Gr(2,5)$. Given an ordinary Gushel--Mukai fourfold $Y$, let $F=F(Y)$ be the Hilbert scheme of conics contained in $Y$. We write $P\subset F\times Y$ for the universal conic, with projections $p\colon P \to F$ and $q\colon P\to Y$.
    
Conics in $\Gr(2,5)$ are of type $\tau$ or of type $\rho$ or of type $\sigma$ (cf. \cite[Section 3.1]{IM}). We will write
    \[ F(Y)= F_\tau(Y)\cup F_\rho(Y)\cup F_\sigma(Y) \]
    for the partition of $F(Y)$ according to the type of conic. As the general conic is of type $\tau$, the subvariety $F_\tau(Y)$ is a dense open in $F(Y)$.
      \end{notation}
      
      \begin{theorem}(Iliev--Manivel \cite{IM})\label{im} Let $Y$ be a general (ordinary) Gushel--Mukai fourfold. The variety $F=F(Y)$ is a smooth projective variety of dimension 5, and the subvarieties $F_\rho(Y), F_\sigma(Y)$ in $F$ are of codimension 2 resp. 1. There exists a morphism
        \[ \pi\colon F\ \to\ X\ ,\]
        where $X$ is a double EPW sextic. The morphism $\pi$ restricted to $F_\tau(Y)$ is an \'etale-locally trivial $\PP^1$-fibration, and $\pi$ contracts $F_\rho(Y)$ and $F_\sigma(Y)$ to points $x_\rho$ resp. $x_\sigma$ on $X$.
        
        This construction defines a dominant rational map 
        \[\nu\colon\ \  \MM_{GM}\ \dashrightarrow\ \MM_{EPW} \]
        from the moduli space of Gushel--Mukai fourfolds to the moduli space of double EPW sextics.
        \end{theorem}
        
        \begin{proof} The smoothness of $F$ is \cite[Theorem 3.2]{IM}; the relation between $F$ and a double EPW sextic is \cite[Proposition 4.18]{IM}, and the fact that a general double EPW sextic is attained in this way is \cite[Corollary 4.17]{IM}.
        
        A new proof can be found in \cite[Theorem 7.12]{DK5}, where the generality condition is made explicit.
         \end{proof}
 
 \begin{remark}\label{lagrang} As an application of Theorem \ref{im}, one can construct families of Lagrangian surfaces in the general double EPW sextic. Indeed, let $X$ be a double EPW sextic associated to a GM fourfold $Y$ via the construction of Theorem \ref{im}. As explained in \cite[Section 5.1]{IM}, for a general GM threefold $Y_3\subset Y$ the Fano surface of conics $F(Y_3)$ gives rise to a Lagrangian surface in $X$.
 
 Similarly, GM fivefolds $Y_5$ containing $Y$ also give rise to Lagrangian surfaces in $X$ \cite[Section 5.2]{IM}.
 \end{remark}
 
 Here is another application of the Iliev--Manivel construction:
 
 \begin{theorem}[Zhang \cite{Zh}]\label{cc} Let $X$ be a double EPW sextic attained by the construction of Theorem \ref{im}. The fixed-locus of the anti-symplectic involution $S\subset X$ is a constant cycle surface, representing $h^4$. That is,  
   \[  \im\bigl( \A^2(S)\to \A^4(X)\bigr)=\QQ[h^4]\ .\]
  \end{theorem}
  
  \begin{proof} That $S$ is a constant cycle surface is proven in \cite[Theorem 4.14]{Zh}. To prove that $S$ represents $h^4$, Zhang uses the relations established by Ferretti \cite{Fe}; however, one can alternatively deduce this from Proposition \ref{AZ} below.
   \end{proof}
     
\subsection{Modular construction}    

More recently, it has been shown that the very general double EPW sextic is also related to a Gushel--Mukai fourfold in terms of moduli spaces:

\begin{theorem}(Perry--Pertusi--Zhao \cite{PPZ})\label{ppz} Let $Y$ be a very general Gushel--Mukai fourfold or sixfold. There exist a Mukai vector $v$ and stability conditions $\sigma$ on the Kuznetsov component $Ku(Y)$, such that
there is an isomorphism
  \[ X\cong M_{v,\sigma}(Ku(Y)) \]
  between a double EPW sextic $X$ and the moduli space $M_{v,\sigma}(Ku(Y))$. The very general double EPW sextic is attained in this way.
  
  (That is, there exists $\MM^\circ_{GM4}\subset\MM_{GM4}$, intersection of a countaby infinite number of dense open subsets, such that over $\MM^\circ_{GM4}$ the double EPW sextic has a modular interpretation.)
  
  \end{theorem}    

\begin{proof} For a general $Y$, the moduli space  $M_{v,\sigma}(Ku(Y))$ exists (and is a smooth projective hyperk\"ahler variety) thanks to
\cite[Theorem 1.7]{PPZ}. For the very general $Y$, the moduli space is identified with a double EPW sextic in \cite[Proposition 5.17]{PPZ}. 
   
For later use, we remark that the construction of \cite{PPZ} is actually done in families over the moduli space of Gushel--Mukai fourfolds. Also, the identification with double EPW sextics
in \cite[Proposition 5.17]{PPZ}, which is done by identifying the period points, can be done relatively over the moduli space of Gushel--Mukai fourfolds.
\end{proof}

\begin{remark} The modular construction induces a dominant morphism
   \[ \nu_{PPZ}\colon\ \ \MM^\circ_{GM4}\ \to\ \MM_{EPW} \ .\]
 As proven in \cite{GLZ}, this morphism $\nu_{PPZ}$ agrees with the rational map $\nu$ of Theorem \ref{im}. 
 
 We note in passing that in \cite[page 30]{FG}, it is claimed that the words ``very general'' in Theorem \ref{ppz} can be replaced by ``general''.
   \end{remark}

\begin{remark} Using the modular interpretation of Theorem \ref{ppz}, the families of Lagrangian surfaces constructed by Iliev--Manivel (cf. Remark \ref{lagrang}) can also be obtained via moduli spaces (this is \cite[Theorem 5.8 and Corollary 5.9]{FGLZ}, which holds true in a more general setting of higher-dimensional hyper-K\"ahler varieties).

Also, Theorem \ref{cc} can be reproven (and generalized to higher-dimensional hyper-K\"ahler varieties) via moduli spaces, at least for the very general double EPW sextic \cite[Theorem 6.7]{FGLZ}.
\end{remark}
 
 \subsection{GM data and Lagrangian data}
 
 The relation between Gushel--Mukai varieties and double EPW sextics has been formalized by Debarre--Kuznetsov: there is a bijection between ``GM data sets'' and ``Lagrangian data sets'' \cite[Theorem 3.6]{DK}.
 
 Let $\MM_{GM}$ denote the moduli space of all (both ordinary and special) Gushel--Mukai fourfolds; this has been constructed in \cite{DK3}.
 
 \begin{theorem}[\cite{DK3}]\label{dk} There is a dominant morphism
   \[ \nu\colon\ \ \MM_{GM} \ \to\ \MM_{EPW}\ ,\]
   that extends the rational map of Theorem \ref{im}.
   
For the very general $m\in \MM_{EPW}$, the fiber $\nu^{-1}(m)$ is isomorphic to the EPW sextic $Z_m$.
\end{theorem}

\begin{proof} This is (a special case of) \cite[Proposition 6.1 and Corollary 6.3]{DK3}.
\end{proof}

 \section{Preliminaries}
 
    \subsection{Generically defined cycles and the Franchetta property}  
   \label{ss:gen}
   
   \begin{definition}\label{frank} Let $\YY\to S$ be a smooth projective morphism, where $\YY, S$ are smooth quasi-projective varieties. We say that $\YY\to S$ has the {\em Franchetta property in codimension $j$\/} if the following holds: for every $\Gamma\in A^j(\YY)$ such that the restriction $\Gamma\vert_{Y_s}$ is homologically trivial for all $s\in S$, the restriction $\Gamma\vert_s$ is zero in $A^j(Y_s)$ for all $s\in S$.
 
 We say that $\YY\to S$ has the {\em Franchetta property\/} if $\YY\to S$ has the Franchetta property in codimension $j$ for all $j$.
 \end{definition}
 
 This property is studied in \cite{BeLi}, \cite{FLV}, \cite{FLV3}, \cite{FLV2}. The following handy ``spread lemma'' implies that in Definition \ref{frank}, it actually suffices to consider the very general fiber:
 
 \begin{lemma}\label{spread} Let $\YY\to S$ be a smooth projective morphism, and $\Gamma\in \A^j(\YY)$. Assume that the restriction $\Gamma\vert_{Y_s}$ is 0 in $\A^j(Y_s)$ for the very general $s\in S$. Then the restriction $\Gamma\vert_{Y_s}$ is 0 in $\A^j(Y_s)$ for all $s\in S$. 
 \end{lemma}
 
 \begin{proof} This is \cite[Lemma 3.1]{Vo}. A proof can be found in \cite[Proposition 2.4]{V3}.
  \end{proof}

 We can also consider a weaker variant of the Franchetta property, by replacing Chow groups $\A^\ast()$ by the groups $\B^\ast()$ of algebraic cycles modulo algebraic equivalence:
 
  \begin{definition}\label{frank2} Let $\YY\to S$ be a smooth projective morphism, where $\YY, S$ are smooth quasi-projective varieties. We say that $\YY\to S$ has the {\em Franchettina property in codimension $j$\/} if the following holds: for every $\Gamma\in \B^j(\YY)$ such that the restriction $\Gamma\vert_{Y_s}$ is homologically trivial for all $s\in S$, the restriction $\Gamma\vert_s$ is zero in $\B^j(Y_s)$ for all $s\in S$.
 
 We say that $\YY\to S$ has the {\em Franchettina property\/} if $\YY\to S$ has the Franchettina property in codimension $j$ for all $j$.
 \end{definition}
 
 The Franchettina property is studied in \cite{BL}.
 
  \begin{notation}\label{def:gd} Given a family $\YY\to S$ as above, with $Y:=Y_s$ a fiber, we write
   \[ \begin{split} \GDA^j_S(Y):=\im\Bigl( 
  \A^j(\YY)\to \A^j(Y)\Bigr)\ ,\\
      \GDB^j_S(Y):=\im\Bigl( 
  \B^j(\YY)\to \B^j(Y)\Bigr)\ \\   
  \end{split}\]
   for the subgroups of {\em generically defined cycles}. 
  In a context where it is clear to which family we are referring, the index $S$ will often be suppressed from the notation.
  \end{notation}
  
  With this notation, the Franchetta (and Franchettina) property amounts to saying that $GDA^\ast_S(Y)$ (resp. $GDB^\ast_S(Y)$) injects into cohomology, under the cycle class map.

 \subsection{Franchetta for $Y$}
 
    \begin{lemma}\label{FrY} Let $Y$ be a Gushel--Mukai variety of dimension $n$.
    
    \noindent
    (\rom1)
    One has
      \[  \GDA^\ast_{\MM_{GM}}(Y) =\bigl\langle h,c_2\bigr\rangle\ ,\]
      where $h\in A^1(Y)$ is the Pl\"ucker hyperplane section and $c_2\in A^2(Y)$ is the restriction of the pullback to $C\Gr(2,5)$ of $c_2(T)$, with $T$ being the tautological bundle on $\Gr(2,5)$.
          
     \noindent
     (\rom2)
     Assume $n\ge 2$ and $Y$ is special (this is no restriction for $n=6$). Then
      $\GDA^\ast_{\MM_{GM}}(Y) $ injects into cohomology.    
            \end{lemma}
      
      \begin{proof}    
      
      \noindent
      (\rom1)
       Instead of the moduli space, we may as well work with the parameter space
       \begin{equation}\label{B}  \bar{B}:= \PP H^0\bigl(C\Gr(2,5), \OO(1)^{ 6-n} \oplus \OO(2)\bigr) \ .\end{equation}   
       Let $B\subset\bar{B}$ denote the dense open parametrizing smooth dimensionally transverse sections, and let $\YY\to B$ denote the universal family of Gushel--Mukai $n$-folds.
       The morphism $\bar{\YY}\to C\Gr(2,5)$ is a projective bundle. The projective bundle formula, plus the argument found in \cite[Proof of Lemma 1.1]{PSY}, implies
        \[   \GDA^\ast_{B}(Y) =\im\Bigl( \A^\ast(C\Gr(2,5))     \to \A^\ast(Y)\Bigr)\ .\]
        
        Since $Y$ is non-singular, $Y$ avoids the vertex $V$ of the cone $C\Gr(2,5)$ and so the inclusion $Y\subset C\Gr(2,5)$ factors over the punctured cone $C^\circ:=C\Gr(2,5)\setminus V$.
        Pullback induces an isomorphism 
          \[  \A^\ast(\Gr(2,5))\cong A^\ast(C^\circ)\ .\]
         Since the Chow ring of $\Gr(2,5)$ is generated by the Pl\"ucker hyperplane and $c_2$  of the tautological bundle \cite[Theorem 5.26]{3264}, this gives the expression for the generically defined cycles.
                 
         \noindent
         (\rom2) A special Gushel--Mukai $n$-fold is  isomorphic to a double cover 
           \[ p\colon\ \ Y\ \rightarrow\ Y^\prime:= \Gr(2,5)\cap H^1\cap\cdots\cap H^{6-n} \ ,\]
           where the $H^j$ are general hyperplane sections, and the branch locus of $p$ is a Gushel--Mukai variety of dimension $n-1$.
          
          By (\rom1) we see that there is an inclusion 
            \[\GDA^\ast_B(Y)\ \ \subset\ p^\ast \A^\ast(Y^\prime)\ .\] 
            We know that $Y^\prime$ has trivial Chow groups (this is a special case of \cite[Theorem 3.17]{PG}, and alternatively can be obtained from the fact that the derived category of $Y^\prime$ has a full exceptional collection \cite[Section 6.1]{Ku}). Since the pullback $p^\ast$ is compatible with cycle class maps, the result follows.
            \end{proof}

 \begin{definition} Let $Y$ be a Gushel--Mukai fourfold. Set
   \[ \Psi_Y:=  c_2\cdot h - \alpha h^3\ \ \in\ \A^3(Y)\ ,\]
   where $\alpha\in\QQ$ is such that $\Psi_Y$ is homologically trivial.
  \end{definition}
  
  \begin{remark}\label{Psi} As shown in Lemma \ref{FrY}, the cycle $\Psi_Y$ is zero for special Gushel--Mukai fourfolds. I do not know whether $\Psi_Y$ is always zero. 
  
  Lemma \ref{FrY}(\rom1) implies that if $Y$ is a Gushel--Mukai fourfold with $\Psi_Y=0$, then $\GDA^\ast_{\MM_{GM}}(Y)$ injects into cohomology.
    \end{remark}

  \subsection{Franchettina for $Y\times Y$} 
  
  \begin{proposition}\label{francheY} Let $\YY\to\MM_{GM}$ be the universal family of Gushel--Mukai varieties of dimension $n\in\{4,6\}$. Let $\YY^{2/\MM_{GM}}\to\MM_{GM}$ denote the relative square.
  This family has the Franchettina property, i.e. for the very general fiber $Y=Y_b, b\in\MM_{GM}$ the cycle class map induces injections
     \[ \GDB^\ast_{B}(Y\times Y)\ \to\ H^\ast(Y\times Y,\QQ) \ .\]  
     \end{proposition}
  
  \begin{proof} For $n=6$ this is proven in \cite[Proposition 4.6]{BL}; let us check that the argument also applies to $n=4$.  We  work with the parameter space $B$ as in \eqref{B}. Thanks to the spread lemma, we may moreover assume $Y$ is ordinary.
  
 We note that the projection $\YY^{2/B}\to \Gr(2,5)\times\Gr(2,5)$ has the structure of a ``stratified projective bundle''  (in the sense of \cite{FLV3}), with strata the diagonal $\Delta_{\Gr(2,5)}$ and its complement.
   Then the stratified projective bundle argument \cite[Proposition 2.6]{FLV3} gives an equality
    \begin{equation}\label{GDAYY} \begin{split} \GDA^\ast_{B}(Y\times Y) &=  \Bigl\langle  (p_i)^\ast  \GDA^\ast_{B}(Y), \Delta_Y \Bigr\rangle\ \\
           &=  \Bigl\langle  (p_i)^\ast(h), (p_i)^\ast(c_2), \Delta_Y \Bigr\rangle\   \\
           \end{split}\end{equation}
    (where $p_i\colon Y\times Y\to Y$, $i=1,2$, denote the two projections). 
    It is easily seen that  $\Delta_Y\cdot(p_i)^\ast(h)$  and  $\Delta_Y\cdot(p_i)^\ast(c_2)$ are decomposable modulo algebraic equivalence, i.e.
      \[   \Bigl\langle \Delta_Y\cdot (p_i)^\ast(h), \Delta_Y\cdot(p_i)^\ast(c_2) \Bigr\rangle =    \Bigl\langle  (p_i)^\ast(h), (p_i)^\ast(c_2) \Bigr\rangle  \ \ \ \subset\ \B^\ast(Y\times Y)\ .\]
      Consequently, modulo algebraic equivalence \eqref{GDAYY} reduces to
        \[ \GDB^\ast_B(Y\times Y) =   \Bigl\langle  (p_i)^\ast(h), (p_i)^\ast(c_2) \Bigr\rangle \oplus \QQ[\Delta_Y]\ .\]
        Since the cohomology class of $\Delta_Y$ is linearly independent from the decomposable classes, and since the family $\YY\to B$ has the Franchettina property (this follows from Lemma \ref{FrY}
        combined with the fact that $\Psi_Y=0$ in $\B^3(Y)\cong\QQ$ for any Gushel--Mukai fourfold), this settles the proposition.  
    \end{proof}

 \subsection{A relation of motives}
 
 As a consequence of the modular construction, we can relate Gushel--Mukai varieties and double EPW sextics on the level of motives:

 \begin{theorem}[\cite{Bul}, \cite{FLV3}]\label{bul} Let $Y$ be a very general Gushel--Mukai fourfold or sixfold, and let $X$ be the double EPW sextic associated to $Y$ via Theorem \ref{ppz}. There is an inclusion of Chow motives
  \[  h(X)\ \hookrightarrow\ \bigoplus h(Y^2)(\ast)\ \ \ \hbox{in}\ \MM_{\rm rat}\ .\]
 \end{theorem}
 
 \begin{proof} This is essentially B\"ulles' result \cite{Bul}, with the improved bound on the exponent obtained in \cite[Theorem 1.1]{FLV3}. For later use, we remark that the argument proving Theorem \ref{bul} can be done in families relative to a base; this is explained in (and crucial to the argument of) \cite{FLV3}.
 \end{proof}
 
 \subsection{Franchettina for $X$}
 
 \begin{proposition}[\cite{BL}] The universal family $\XX\to\MM_{GM4}$ has the Franchettina property. That is, for the very general double EPW sextic $X$ there are injections
   \[ \GDB^\ast_{\MM_{GM4}}(X)\ \hookrightarrow\ H^\ast(X,\QQ)\ .\]
  \end{proposition}
  
  \begin{proof} This is proven in \cite[Corollary 8.2]{BL}. In a nutshell, this
  follows from the motivic relation of Theorem \ref{bul}, combined with Proposition \ref{francheY}.
   \end{proof}

 \subsection{Franchetta for $X$ ?} With Michele Bolognesi, we identified the anti-invariant part of the Chow ring of double EPW sextics:

 \begin{proposition}[\cite{BL2}]\label{minus} Let $X$ be a double EPW sextic associated to some Gushel--Mukai fourfold $Y$. There are split injections
   \[   \A^\ast(X)^- \ \hookrightarrow\   \bigoplus \A^\ast(Y)\oplus \QQ^r     \ ,\]
   where $\A^\ast()^-$ denotes the $-1$-eigenspace for the anti-symplectic involution $\iota$ on $X$.
   These injections commute with cycle class maps and send generically defined cycles to generically defined cycles (with respect to $B$).
  \end{proposition}
  
  \begin{proof} This is \cite[Proposition 4.4]{BL2}, which is proven using the quadratic relation obtained by Zhang \cite{Zh}.
   Note that the result in \cite{BL2} is proven over some dense open subset of the parameter space $B$, where $B$ is as in \eqref{B}. But then by the spread lemma, the result is true over any point of $B$ for which both $Y$ and $X$ are smooth.
     \end{proof}
  
As a consequence of Proposition \ref{minus}, to prove the Franchetta property for $X$, one is reduced to proving the Franchetta property for the quotient $X/\langle\iota\rangle$ and for $Y$. In particular, we have the following consequence which will be exploited below:

\begin{corollary}\label{+} Let $\XX\to \MM_{GM}$ be the universal family of double EPW sextics. Assume $X=X_b$ such that $b\in B$ parametrizes a special Gushel--Mukai fourfold. Then
  \[  \GDA^\ast_{B}(X)\cap \A^\ast_{hom}(X)\ \subset\ \A^\ast(X)^+ \]
  (where $\A^\ast(X)^+$ denotes the $+1$-eigenspace for the anti-symplectic involution $\iota$ on $X$).
\end{corollary}

\begin{proof} The involution $\iota$ is defined on $\XX$ and its action commutes with fiberwise restriction, and so we have
  \[ \GDA^\ast_{B}(X) \cap \A^\ast(X)^\pm = \im\Bigl( \A^\ast(\XX)^\pm\to \A^\ast(X)\Bigr)\ .\]
 
 Let $Y=Y_b$ be a special Gushel--Mukai fourfold, and $X=X_b$ the associated double EPW sextic. Proposition \ref{minus} presents us with injective maps
   \[   \GDA_{B}^\ast(X)^- \ \hookrightarrow\   \bigoplus \GDA_{B}^\ast(Y)\oplus \QQ^r     \ ,\]  
   commuting with cycle class maps. It follows that we have injective maps
    \[   \GDA_{B}^\ast(X)^-\cap \A^\ast_{hom}(X) \ \hookrightarrow\   \bigoplus \GDA_{B}^\ast(Y)\cap \A^\ast_{hom}(Y)     \ .\]  
    The right-hand side is zero whenever $Y$ is special (Lemma \ref{FrY}), and so
    \[  \GDA_{B}^\ast(X)^-\cap \A^\ast_{hom}(X) =0\ .\]
    This proves the corollary.
\end{proof}

\subsection{The Chow ring of $Z$}  
  
 \begin{proposition}\label{AZ} Let $Z\subset\PP^5$ be an EPW sextic having only quotient singularities. Let $h\in\A^1(Z)$ denote the restriction of a hyperplane section.
 
 \noindent
 (\rom1) We have
   \[   \A^i(Z)\cdot h =\QQ[h^{i+1}]\ \ \hbox{in}\ \A^{i+1}(Z)\ .\]
 
 \noindent
 (\rom2) We have
    \[  \A^i(Z)\cdot \A^{4-i}(Z) =\QQ[h^4]\ \ \hbox{in}\ \A^{4}(Z)\ \ \forall 0<i<4\ .\]
  \end{proposition}
  
  \begin{proof} Point (\rom1) is elementary, and holds true for any hypersurface with at most quotient singularities. It follows simply from the observation that
    \[    \A^i(Z)\cdot h =  \phi^\ast \phi_\ast \A^i(Z)\ ,\]
    where $\phi\colon Z\hookrightarrow\PP^5$ denotes the inclusion morphism.
    
    Point (\rom2) is not elementary; it holds true more generally for any Calabi--Yau hypersurface having at most quotient singularities. This is proven by Voisin for smooth hypersurfaces \cite{V13}, and 
    in \cite[Theorem 1.2]{LV} we have checked that Voisin's argument also applies in the presence of quotient singularities.  
   \end{proof}

 \subsection{MCK decomposition}
\label{ss:mck}

\begin{definition}[Murre \cite{Mur}] Let $X$ be a smooth projective variety of dimension $n$. We say that $X$ has a {\em CK decomposition\/} if there exists a decomposition of the diagonal
   \[ \Delta_X= \pi^0_X+ \pi^1_X+\cdots +\pi_X^{2n}\ \ \ \hbox{in}\ \A^n(X\times X)\ ,\]
  such that the $\pi^i_X$ are mutually orthogonal idempotents and $(\pi_X^i)_\ast H^\ast(X,\QQ)= H^i(X,\QQ)$.
  
  (NB: ``CK decomposition'' is shorthand for ``Chow--K\"unneth decomposition''.)
\end{definition}

\begin{remark} Murre has conjectured that any smooth projective variety should have a CK decomposition \cite{Mur}, \cite{J4}. 
\end{remark}

\begin{definition}[Shen--Vial \cite{SV}] Let $X$ be a smooth projective variety of dimension $n$, and let $\Delta_X^{sm}\in \A^{2n}(X\times X\times X)$ denote the class of the small diagonal
  \[ \Delta_X^{sm}:=\bigl\{ (x,x,x)\ \vert\ x\in X\bigr\}\ \subset\ X\times X\times X\ .\]
  An {\em MCK decomposition\/} is defined as a CK decomposition $\{\pi_X^i\}$ of $X$ that is {\em multiplicative\/}, i.e. it satisfies
  \[ \pi_X^k\circ \Delta_X^{sm}\circ (\pi_X^i\times \pi_X^j)=0\ \ \ \hbox{in}\ \A^{2n}(X\times X\times X)\ \ \ \hbox{for\ all\ }i+j\not=k\ .\]
  
 (NB: ``MCK decomposition'' is shorthand for ``multiplicative Chow--K\"unneth decomposition''.) 
  \end{definition}
  
  \begin{remark} The small diagonal (when considered as a correspondence from $X\times X$ to $X$) induces the {\em multiplication morphism\/}
    \[ \Delta_X^{sm}\colon\ \  h(X)\otimes h(X)\ \to\ h(X)\ \ \ \hbox{in}\ \MM_{\rm rat}\ .\]
 Let us assume $X$ has a CK decomposition
  \[ h(X)=\bigoplus_{i=0}^{2n} h^i(X)\ \ \ \hbox{in}\ \MM_{\rm rat}\ .\]
  By definition, this decomposition is multiplicative if for any $i,j$ the composition
  \[ h^i(X)\otimes h^j(X)\ \to\ h(X)\otimes h(X)\ \xrightarrow{\Delta_X^{sm}}\ h(X)\ \ \ \hbox{in}\ \MM_{\rm rat}\]
  factors through $h^{i+j}(X)$.
  
  If $X$ has an MCK decomposition, then setting
    \[ \A^i_{(j)}(X):= (\pi_X^{2i-j})_\ast \A^i(X) \ ,\]
    one obtains a bigraded ring structure on the Chow ring: that is, the intersection product sends $\A^i_{(j)}(X)\otimes \A^{i^\prime}_{(j^\prime)}(X) $ to  $\A^{i+i^\prime}_{(j+j^\prime)}(X)$.
    
      It is conjectured that for any $X$ with an MCK decomposition, one has
    \[ \A^i_{(j)}(X)\stackrel{??}{=}0\ \ \ \hbox{for}\ j<0\ ,\ \ \ \A^i_{(0)}(X)\cap \A^i_{hom}(X)\stackrel{??}{=}0\ ;\]
    this is related to Murre's conjectures B and D, that have been formulated for any CK decomposition \cite{Mur}, \cite{J4}.

  The property of having an MCK decomposition is severely restrictive, and is closely related to Beauville's ``splitting property' conjecture'' \cite{Beau3}. 
  To give an idea of what is known: hyperelliptic curves have an MCK decomposition \cite[Example 8.16]{SV}, but the very general curve of genus $\ge 3$ does not have an MCK decomposition \cite[Example 2.3]{FLV2}. 

For more background on this concept, and for examples of varieties with an MCK decomposition, we refer to \cite[Section 8]{SV}, as well as \cite{V6}, \cite{SV2}, \cite{FTV}, \cite{37}, \cite{39}, \cite{40}, \cite{44}, \cite{FLV2}, \cite{60}, \cite{55}, \cite{59}, \cite{38}, \cite{NOY}.
    \end{remark}

	\section{Main result} We are now ready to prove the main result of this note:
	
	\begin{theorem}\label{main} Let $X$ be a double EPW sextic. The generalized Franchetta conjecture is true for $X$ in codimension $>2$, that is
	  \[  \GDA^i_{\MM_{EPW}}(X) = \QQ [h^i]\ \ \ \hbox{for\ all\ $i\not=2$\ .}\]
	  \end{theorem}
	  		
	The proof of Theorem \ref{main} is split into several steps, and will occupy the bulk of this section.

\subsection{Caution} Before embarking on the proof, a cautionary remark is in order. To prove Theorem \ref{main}, we need to deal with generically defined cycles
  \[  \GDA^\ast_{\MM_{EPW}}(X)\ ,\]
  for $X$ a very general double EPW sextic. To this end, we can pullback the universal family $\XX\to\MM_{EPW}$ (via the morphism $\nu$ of Theorem \ref{dk}) and work with the base-changed family
$\XX^\nu\to \MM_{GM}$.   
Over some open $\MM_{GM}^\circ\subset\MM_{GM}$, the Iliev--Manivel construction (Theorem \ref{im}) gives rise to the universal family $\XX^{}\to\MM^\circ_{GM}$, which is fiberwise isomorphic to 
$\XX^\nu$ over $\MM_{GM}^\circ$. These families $\XX^\nu$ and $\XX^{}$ are different, and it is not a priori clear that generically defined cycles with respect to the one family coincide with generically defined cycles with respect to the other family.\footnote{This subtle point was raised by the referee of \cite{BL2}, whom we thank in passing.} 

However, in \cite[Lemma 2.17]{BL2}, we have checked that the generically defined cycles with respect to these two families coincide. It follows that the notation
  \[  \GDA^\ast_{\MM_{GM}}(X) \]
  is unambiguous, and we are at liberty to switch from one family to the other (which is what we will do at the end of the proof).
			
	\subsection{First step}
		
	We will use the Iliev--Manivel construction of Theorem \ref{im}, starting with
		 a Gushel--Mukai fourfold $Y$.	
		For $Y$ sufficiently general, the Hilbert scheme $F(Y)$ parametrizing
		conics contained in $Y$ is a smooth projective variety of dimension $5$
		\cite[Theorem 3.2]{IM}. There exists a morphism $\pi\colon F(Y)\to X$ to a
		double EPW sextic $X$, and this morphism $\pi$ is essentially a $\PP^1$-fibration.
		More precisely (as shown in \cite[Section 4.4]{IM}), there is a fiber diagram of
		morphisms
		\begin{equation}\label{diag}
				\xymatrix{
			\hat{F}(Y) \ar[rr]^{\beta} \ar[d]^{\phi_F} & & \hat{X} \ar[rr] \ar[d]^{\phi_X} &
			& \hat{Z} \ar[d]^{\phi_Z}\\
			F(Y)  \ar[rr]^\pi & & X \ar[rr]^f & & \ \ Z\ ,
		}
		\end{equation}
	where $\beta$ is a $\PP^1$-fibration, 
	and where the morphism $\phi_Z$ is the blow-up of a
		certain point (the ``Pl\"ucker hyperplane point'') $z$ in the EPW sextic $Z$. Consequently
		$\phi_X$ is the blow-up of the two points $x_\rho,x_\sigma\in X$ lying over $z$. In addition, the
		morphism $\phi_F$ is the blow-up of the locus $F_\rho(Y)\subset F(Y)$ of conics
		of type $\rho$ ({cf.} \cite[Section 3.1]{IM}\,; this locus $F_\rho(Y)$ is
		a three-dimensional quadric), and $\hat{F}(Y)$ can be identified with the nested
		Hilbert scheme parameterizing pairs $(c,V_4)$ where $c$ is a conic in $Y$ and
		$V_4\subset V_5$ is a hyperplane such that $c$ lies in $\operatorname{Gr}(2,V_4)$.
		The morphism $\pi$ contracts the loci $F_\rho(Y)$ and $F_\sigma(Y)$ (which is
		the divisor of conics of type $\sigma$) to the two points $x_\rho,x_\sigma\in X$. 
		This last remark immediately implies the following, which will come in useful below\,:
		
		\begin{lemma}\label{Atriv} Given any smooth Gushel--Mukai fourfold $Y$, let
			$\A^j_{\rho\sigma}(F(Y))$ denote the subgroup of $\A^j(F(Y))$ spanned by cycles
			supported on $F_\rho(Y)\cup F_\sigma(Y)$. Then
			\[ \pi_\ast \A^j_{\rho\sigma}(F(Y))=\begin{cases} 0\ \ \ \ \ \ \forall j\le 4\ ,\\
			          \QQ[x_\rho] + \QQ[x_\sigma]\ \ \ \ \hbox{for}\ j=5\ .\\
			          \end{cases}    
			\]
		\end{lemma}

		Let us now work family-wise. Let $\bar{B}$ be the parameter space as in \eqref{B} and let $B\subset\bar{B}$ be the Zariski open parametrizing smooth
		Gushel--Mukai fourfolds $Y$ for which $F(Y)$ is smooth of dimension 5.
		 This gives rise to the universal families of (smooth)
		Gushel--Mukai fourfolds $\YY\to B$ and (smooth 5-dimensional) Hilbert schemes $\FF\to B$.
		The constructions forming the diagram
		(\ref{diag}), being geometric in nature, can be performed family-wise, giving
		rise to a family-version of diagram (\ref{diag}). That is, there exists a fiber
		diagram of $B$-schemes
		
		$$\xymatrix{
			\hat{\FF} \ar[rr]^{\beta_\XX} \ar[d]^{\phi_\FF} & & \hat{\XX} \ar[rr] \ar[d]^{\phi_\XX} &
			& \hat{\ZZZ} \ar[d]^{\phi_\ZZZ}\\
			\FF  \ar[rr]^{\pi_\XX} & & \XX \ar[rr]^{f_\YY} & &\ \  \ZZZ\ 
		}$$
		such that for any $b\in B$, by base-changing over $b\hookrightarrow B$, we
		recover diagram (\ref{diag}) for the Gushel--Mukai fourfold $Y=Y_b$ with
		associated double EPW sextic $X=X_b$. In particular, the morphism $\beta_{\XX}$ is a
		$\PP^1$-fibration, and the morphisms $\phi_\FF,\phi_\XX,\phi_\ZZZ$ are blow-ups.
		
		The link with the universal double EPW sextic $\XX_{}\to\MM_{EPW}$ is as
		follows\,: it is known that for a general Gushel--Mukai fourfold $Y=Y_b$ the
		associated sextic $Z=Z_b$ is a general EPW sextic (Theorem \ref{im}), and
		so the morphism $B\to\MM_{EPW}$ is dominant.

The first step of the proof consists of the following lemma:
		
		\begin{lemma}\label{1st} Let $F(\Gr)$ be the Hilbert scheme parameterizing
			conics in $\Gr=\operatorname{Gr}(2,5)$. For any smooth ordinary Gushel--Mukai fourfold $Y$, there is equality   
			\[   \GDA_B^i(F(Y)) = \im\Bigl( 
			\A^i(F(\Gr))\xrightarrow{\phi^\ast} \A^i(F(Y))\Bigr)\ ,\]   
			where $\phi\colon F(Y)\hookrightarrow F(\Gr)$ denotes the natural inclusion.
		\end{lemma}
		
		\begin{proof} This is proven just as \cite[Lemma 3.1]{FLV}, which in its turn
			is based on \cite[Lemma 2.1]{PSY}. 
			That is, let $\bar{\FF}\to\bar{B^\prime}$ be the
			universal family of Hilbert schemes of conics in (possibly singular) ordinary Gushel--Mukai fourfolds. Since for any given conic there exists a Gushel--Mukai fourfold not containing it, the
			projection $p\colon \bar{\FF}\to F(\Gr)$ is a $\PP^{r-1}$-fibration (where $r$
			is such that $\bar{B}\cong\PP^r$). Using the projective bundle formula, any
			$\alpha\in \A^i(\bar{\FF})$ can be written
			\[ \alpha= \sum_k p^\ast(z_k)\xi^k  \ \ \ \hbox{in}\  \CH^i(\bar{\FF})\ ,\]
			where $z_k\in \A^\ast(F(\Gr))$ and $\xi:= c_1(\OO_p(1))\in
			\A^1(\bar{\FF})$. One checks
		that $\xi$ is a linear
			combination of cycles pulled back from $F(\Gr)$ and cycles pulled back from 
			$\bar{B}$. (Indeed, let $h\in \A^1(\bar{B})$ be a hyperplane section, and let $q\colon \FF\to \bar{B}$ denote the projection. We have
			$q^\ast(h)=\nu\, \xi+p^\ast(b)$, for some $\nu\in\QQ$ and $b\in \A^1(F(G))$. Assume for a moment $\nu$ were zero. Then we would 
			have $q^\ast(h^{\dim\bar{B}})=p^\ast(b^{\dim \bar{B}})$ in $\A^{\dim\bar{B}}(\FF)$. But the right-hand side is zero, since $\dim\bar{B}>\dim F(\Gr)=13$, while the left-hand side is non-zero\,; contradiction.)
			But cycles pulled back from $\bar{B}$ are zero when restricting to a
			fiber $F(Y_b)$, and so the restriction of $\alpha$ to  $F(Y_b)$ is the
			restriction of a cycle on $F(\Gr)$.    
		\end{proof}
	 		
	\subsection{Second step: the Chow ring of $F(\Gr)$}
	
	It remains to understand the Chow groups of $F(\Gr)$. 
		
	\begin{proposition}\label{2nd} We have
	  \[ \A^\ast(F(\Gr))=\bigl\langle D, D^\prime, d_2, d_3\bigr\rangle + \im\Bigl( \A^\ast_{}(F_\rho(\Gr)\cup  F_\sigma(\Gr))\to A^\ast(F(\Gr))\Bigr)\ ,\]
	  where $D,D^\prime\in\A^1(F(\Gr))$ are divisors and $d_j\in\A^j(F(\Gr))$ is a codimension $j$ cycle.
	  \end{proposition}

	\begin{proof}
	Since $F(\Gr)$ is a smooth
		projective spherical variety (of dimension $13$) \cite[Section 3.1]{IM}, its
		Chow groups are finite-dimensional and the cycle class map induces an isomorphism 
		\[ \A^\ast(F(\Gr))\cong H^\ast(F(\Gr))\ .\] 
		We are thus reduced to determining the cohomology ring of $F(\Gr)$.
		
		To this end, we remark that $F(\Gr)$ is birational to a simpler variety $S(\Gr)$\,:~as
		explained in \cite[Section 3.1]{IM}, there is a diagram
				$$\xymatrix{ & & \hat{F}(\Gr) \ar[dll]_{\phi_S}  \ar[drr]^{\phi_{F}} & & \\
			\quad	S(\Gr) \quad \ar@{-->}[rrrr] ^\phi& & & &\quad  F(\Gr). \quad
		}$$
		Here, $\hat{F}(\Gr)$
	is the nested
		Hilbert scheme parametrizing pairs $(c,V_4)$ of conics $c$ in $\Gr$ and hyperplanes
		$V_4\subset V_5$ such that $c$ lies in $\operatorname{Gr}(2,V_4)$. The morphism
		$\phi_{F}$ is the blow-up of the codimension $2$ subvariety $F_\rho(\Gr)\subset
		F(\Gr)$ parameterizing conics of type $\rho$. The variety $S(\Gr)$ parametrizes
		pairs $(P,V_4)$ where $P$ is a projective plane inside $\PP(\wedge^2 V_4)$, and
		the morphism $\phi_S$ is the contraction of the two disjoint divisors $E_\rho(\Gr),
		E_\sigma(\Gr)$ (corresponding to conics of type $\rho$ resp. $\sigma$ in $\Gr$) to
		 two disjoint subvarieties $S_\rho, S_\sigma\subset S(\Gr)$ of
		codimension $6$. Let us write $S_\tau:= S(\Gr)\setminus (S_\rho\cup S_\sigma)$.
		
		The subvariety $F_\rho(\Gr)$ inside $F(\Gr)$ is a union of orbits, hence has trivial Chow groups. This implies that $\hat{F}(\Gr)$ has trivial Chow groups. The variety $S(\Gr)$, being dominated
		by $\hat{F}(\Gr)$, also has trivial Chow groups.
	
	By construction, $S(\Gr)$ admits a morphism $p\colon S(\Gr)\to
			\PP(V_5^\vee)\cong\PP^4$ which
			is a $\operatorname{Gr}(3,6)$-bundle \cite[Remark p.~402]{IM}. 
			One has
			\[ \A^\ast(\operatorname{Gr}(3,6))=\QQ[c_1,c_2,c_3]/I\ ,\]
			where $c_j$ are the Chern classes of the tautological bundle, and $I$ is the
			complete intersection ideal generated by one relation in degree $4$, one
			relation in degree $5$ and one relation in degree $6$
			\cite[Theorem 5.26]{3264}. The  Chern classes of the relative tautological bundle of $p$ provide classes $d_j\in \A^j(S(\Gr))$, which  restricted to any fiber of $p$ give
			the $c_j$. 
Applying the Leray spectral sequence, we
			obtain an isomorphism of $\QQ$-vector spaces
			\[ H^\ast(S(\Gr),\QQ)= H^\ast(\PP^4,\QQ)\otimes
			\QQ[d_1,d_2,d_3]/I\ , \]
	where $H^\ast(\PP^4,\QQ)$ is identified with the pullback $p^*H^\ast(\PP^4,\QQ)$.
	Since $S(\Gr)$ has trivial Chow groups, this implies
	\[ \A^\ast(S(\Gr))\cong H^\ast(S(\Gr),\QQ)=     \Bigl\langle D, D^\prime, d_2,d_3\Bigr\rangle  \ , \]	
	where $D,D^\prime$ are divisors and $d_j\in\A^j(S(\Gr))$.
			
	The birational map $\phi$ is an isomorphism outside $F_\rho(G)\cup F_\sigma(G)$, and so
	 \[  \A^\ast(F(\Gr))= \phi_\ast \A^\ast(S(\Gr)) + \im \Bigl( \A^\ast_{}(F_\rho(\Gr)\cup  F_\sigma(\Gr))\to A^\ast(F(\Gr))\Bigr)\ .\]
	 This ends the proof.
	 		 \end{proof}

\subsection{Third step: generically defined cycles on $F(Y)$}

		\begin{proposition}\label{3rd} 
	Let $Y$ be a very general Gushel--Mukai fourfold, and $\pi\colon F(Y)\to X$ the morphism to the associated double EPW sextic as above. Let $\xi\in\A^1(F(Y))$ be an ample divisor.
	  We have
			\[
			\GDA_B^\ast(F(Y))= \Bigl\langle \pi^\ast(h), \xi, \pi^\ast(b_2)\Bigr\rangle +    \A^\ast_{\rho\sigma}(F(Y)) \ ,
			\]
		for some $b_2\in\GDA^2_B(X)$.
		\end{proposition}
		
	\begin{proof}	
	Combining Lemma \ref{1st} and Proposition \ref{2nd}, we find
	\begin{equation}\label{gdfy}  \GDA_B^\ast(F(Y))= \Bigl\langle 	 D, D^\prime, d_2, d_3\Bigr\rangle\vert_{F(Y)} + \A^\ast_{\rho\sigma}(F(Y)) \ .\end{equation}
	
	For the very general $Y$, the quasi-projective variety $F_\tau(Y)$ (which is a dense open in $F(Y)$) has Picard number 2, and $A^1(F_\tau(Y))$ is generated by the restrictions of $D$ and $D^\prime$. Since the divisors
	$\pi^\ast(h)$ and $\xi$ are linearly independent in the Picard group of $F_\tau(Y)$, we have
	  \begin{equation}\label{div} \bigl\langle D, D^\prime\bigr\rangle = \bigl\langle \pi^\ast(h), \xi \bigr\rangle\ .\end{equation}
	
	As for $d_2\in \A^2(F(Y))$, let us assume that the restriction $d_2\vert_{F(Y)}$ is not in $\A^\ast_{\rho\sigma}(F(Y))$ (if this is the case, we may simply omit $d_2$ in equality \eqref{gdfy}).
	The restriction $\pi_\tau$ of $\pi$ to the open $F_\tau(Y)$ is a $\PP^1$-fibration over $X_\tau:=X\setminus (x_\rho\cup x_\sigma)$. The projective bundle formula then implies 
	\[  \GDA^2_B(F_\tau(Y)) = (\pi_\tau)^\ast \GDA^2_B(X_\tau) \oplus (\pi_\tau)^\ast \GDA^1_B(X_\tau) \cdot \xi\ .\]
	In particular, we can write
	  \[ d_2 = \pi^\ast (b_2) + \alpha \pi^\ast(h)\cdot \xi + \omega\ \ \hbox{in}\ \A^2(F(Y))\ ,\]
	  for some $b_2\in\GDA^2_B(X)$ and $\omega\in  \A^2_{\rho\sigma}(F(Y)) $. We may thus replace $d_2$  by $ \pi^\ast (b_2) $ in \eqref{gdfy}.	  
	  	 	  
	  It remains to get rid of $d_3\in\A^3(F(Y))$ in \eqref{gdfy}. Just as for $d_2$, we may assume that the restriction $d_3\vert_{F(Y)}$ is not in $A^3_{\rho\sigma}(F(Y))$ (otherwise, we can directly omit $d_3$ from equality \eqref{gdfy}).
	  We now claim the following:
	  
	  \begin{claim}\label{d3} The third Chern class $c_3(F(Y)):= c_3(T_{F(Y)})$ satisfies
	  \[  c_3(F(Y))= Q(d_3, d_2, D,D^\prime)\vert_{F(Y)}  + \omega \ \ \ \hbox{in}\ \A^3(F(Y))\ ,\]
	  where $Q$ is a degree 3 homogeneous polynomial in which $d_3$ occurs with non-zero coefficient, and $\omega\in \A^\ast_{\rho\sigma}(F(Y))$.
	\end{claim}  
	
	\begin{claim}\label{d32} The third Chern class $c_3(F(Y))$ satisfies
	  \[  c_3(F(Y))= Q^\prime(d_2, D,D^\prime)\vert_{F(Y)}  + \omega^\prime \ \ \ \hbox{in}\ \A^3(F(Y))\ ,\]
	  where $Q^\prime$ is a degree 3 homogeneous polynomial, and $\omega^\prime\in \A^\ast_{\rho\sigma}(F(Y))$.	  
	  \end{claim}
	  
	Comparing these two claims, we find that the restriction  $d_3\vert_{F(Y)}$ can be expressed in terms of $d_2$, the divisors $D,D^\prime$ plus elements in $ \A^\ast_{\rho\sigma}(F(Y))$. That is, we have the right to omit $d_3$ in \eqref{gdfy}.	
	
Let us proceed to prove the claims. 

\vskip0.5cm
\noindent
{\it Proof of Claim \ref{d3}.} The only thing to prove is that $d_3$ occurs with non-zero coefficient.
For this, it will be helpful to look at what happens inside the variety $S(\Gr)$ birational to $F(\Gr)$ (cf. the proof of Proposition \ref{2nd}).

The strict transform $\bar{F(Y)}$ of $F(Y)$ in $S(\Gr)$ may be singular, but it contains a smooth open subvariety $U$ isomorphic to $F_\tau(Y)$; this open $U$ is just the
intersection of $\bar{F(Y)}$ with the open $S_\tau:= S(\Gr)\setminus (S_\rho\cup S_\sigma)$. Let us compute the Chern class $c_3(U):=c_3(T_U)$ of the tangent bundle of $U$. Since
$F(Y)$ contains the dense open $F_\tau(Y)$ which is isomorphic to $U$, to prove the claims it suffices to prove the corresponding claims for $U$, i.e. it will suffice to prove that $c_3(U)$ contains $d_3$ with a non-zero coefficient.

The variety $S(\Gr)$ is a relative Grassmannian $p\colon S(\Gr)\to \PP^4$; the fibers of $p$ are Grassmannians $\Gr(3,6)$.
The tangent bundle of $S(\Gr)$ is $T^\ast\otimes Q$ (where $T$ and $Q$ are the relative tautological bundle resp. universal quotient bundle).
An easy calculation then gives that the third Chern class can be written
  \begin{equation}\label{c3}   \begin{split} c_3(S(\Gr)) &= 3 c_3(Q) + 3 c_3(T^\ast) +  P(d_1,d_2, p^\ast(h))\\
   &=   6 d_3 + P(d_1,d_2, p^\ast(h))\ \ \ \ \ \ \hbox{in}\ \A^3(S(\Gr))\ ,\\
   \end{split}\end{equation}
  where $P$ is a homogeneous degree 3 polynomial.
  
  The codimension 8 subvariety $\bar{F(Y)}$ inside $S(\Gr)$ has fundamental class
    \[  [\bar{F(Y)}] = R(d_1,d_2,d_3, p^\ast(h))  \ \ \in\ \A^8(S(\Gr))\ ,\]
    where $R()$ is some homogeneous degree 8 polynomial. We can write
      \begin{equation}\label{R}  R(d_1,d_2,d_3, p^\ast(h))=  \sum_{j=0}^4  p^\ast(h^j) R_{8-j}(d_1,d_2,d_3)\ ,\end{equation}
      where the $R_{8-j}()$ are homogeneous polynomials of degree $8-j$.
      
      As we have seen above, the Chow ring of $S(\Gr)$ is of the form
      \[  \A^\ast(S(\Gr))=   \A^\ast(\PP^4)\otimes
			\QQ[d_1,d_2,d_3]/I\ , \]  
where the ideal $I$ is relations is generated by relations in degree 4, 5 and 6 involving all monomials of degree 4, 5 and 6. Using the relation in degree 4, we find that
  \[ d_3\cdot d_1\ \ \in\ \bigl\langle d_1, d_2\bigr\rangle\ .\]
  Using the relation in degree 5, we then find that
   \[ d_3\cdot d_2\ \ \in\ 	\bigl\langle d_1, d_2\bigr\rangle\ .\]
   Finally, from the relation in degree 6 we deduce that
   \[ d_3\cdot d_3\ \ \in\  \bigl\langle d_1, d_2\bigr\rangle\ .\]
This implies that any polynomial $R_i(d_1,d_2,d_3)$ of degree $4\le i \le 8$ satisfies
  \[  R_i(d_1,d_2,d_3)\ \ \in\ \bigl\langle d_1, d_2\bigr\rangle\ .\]
  In particular, the expression \eqref{R} gives us that the fundamental class of $\bar{F(Y)}$ can be expressed without using $d_3$, i.e.
  \[  [\bar{F(Y)}] = R(d_1,d_2, p^\ast(h))  \ \ \in\ \A^8(S(\Gr))\ .\]
  The same then holds for the subvariety $U$ inside $S_\tau$:
    \[  [U] = R(d_1,d_2, p^\ast(h))  \ \ \in\ \A^8(S_\tau)\ .\]  
   Now the exact sequence
   \[   0\  \to\  T_U\ \to\ T_{S_\tau}\vert_{U}\ \to\ {\mathcal {O}}(U)\vert_U\ \to\ 0 \]
   gives that
     \[ c_3(U) = 6 d_3\vert_U + P^\prime(d_1,d_2,p^\ast(h))\ \ \ \hbox{in}\ \A^3(U)\ .\]
      
  Since by assumption the restriction of $d_3$ to $U$ is non-zero (otherwise, $d_3\vert_{F(Y)}$ would be in $\A^3_{\rho\sigma}(F(Y))$, which we have excluded), this establishes the claim.  
    
    \vskip0.5cm
\noindent
{\it Proof of Claim \ref{d32}.} We consider the morphism 
  \[ \pi\colon F:= F_\tau(Y)\ \to\  X_\tau:=X\setminus (x_\rho\cup x_\sigma)\ ,\] 
which is an \'etale-locally trivial $\PP^1$-fibration. 

The relative tangent bundle $T_\pi:=T_{F/X_\tau}$ has rank 1 and so $c_j(T_{\pi})=0$ for $j>1$.  
Then, using the exact sequence
   \[  0 \ \to\ T_{\pi}\ \to\ T_F\ \to\ \pi^\ast T_{X_\tau}\ \to\ 0 \]
   combined with the fact that $c_j(T_{X_\tau})=0$ for $j$ odd (because $X_\tau$ is open in $X$ and $X$ is hyper-K\"ahler), we find
    \[ c_3(F) =  \pi^\ast c_2(X_\tau)\cdot  c_1(T_\pi)    \ \ \ \hbox{in}\ \A^3(F)\ .\]
  Taking the closure in $F(Y)$, this implies
   \[  c_3(F(Y)) = \pi^\ast c_2(X) \cdot \bar{c_1}(T_\pi) + \omega     \ \ \ \hbox{in}\ \A^3(F(Y))\ ,\]
   where $\bar{c_1}(T_\pi)$ is some divisor class restricting to ${c_1}(T_\pi)$, and $\omega\in  \A^3_{\rho\sigma}(F(Y))  $.     
   But $\pi^\ast c_2(X)$ (being generically defined) can be expressed in terms of $d_2, D, D^\prime$ and $\A^\ast_{\rho\sigma}(F(Y))$, and likewise
   $\bar{c_1}(T_\pi)$ (being generically defined) can be expressed in terms of $D, D^\prime$ and $\A^\ast_{\rho\sigma}(F(Y))$. It follows that
    \[ c_3(F(Y))\ \ \in\ \bigl\langle d_2, D, D^\prime\bigr\rangle\ \ + \A^3_{\rho\sigma}(F(Y))\ ,\]
    as claimed.
    		\end{proof}

\subsection{Proof in codimension 3} We are now ready to prove Theorem \ref{main} in codimension 3:

\begin{proof}(of Theorem \ref{main} for $i=3$) We work over the irreducible open $B^\prime\subset\bar{B}$ where both the Gushel--Mukai fourfold and the associated double EPW sextic are smooth.

Let $X=X_b$ be a very general fiber, and
$a\in \GDA^3_{B^\prime}(X)$. Then $a$ is proportional to $\pi_\ast (\pi^\ast(a)\cdot \xi)$ in $\A^3(X)$.
Looking at Proposition \ref{3rd}, one can write
  \[   \pi^\ast(a) \in \Bigl\langle  \pi^\ast(h), \pi^\ast(b_2), \xi\Bigr\rangle + \A^3_{\rho\sigma}(F(Y))\ .\]
  Being in codimension 3, we do not need to worry about $\A^\ast_{\rho\sigma}(F(Y))$ (cf. Lemma \ref{Atriv}). Let us consider the elements
   \[   \pi^\ast(h^3)\cdot\xi, \ \pi^\ast(h^2)\cdot\xi^2,\  \pi^\ast(h)\cdot\xi^3, \ \xi^4, \ \pi^\ast(b_2\cdot h)\xi, \ \pi^\ast(b_2)\cdot\xi^2\ \ \ \ \in\ \A^4(F(Y))\ .\]
  The pushforward under $\pi$ consists of the elements
   \begin{equation}\label{list}  h^3,\ h^2\cdot\pi_\ast(\xi^2),\ h\cdot \pi_\ast(\xi^3),\ \pi_\ast(\xi^4),\ b_2\cdot h,\  b_2\cdot\pi_\ast(\xi^2)\ \ \ \in\ \A^3(X)\ .\end{equation}
   By what we have said above, we know that $a\in \GDA^3_{\MM_{GM}}(X)$ is in the $\QQ$-linear span of these elements, for $b\in B^\prime$ very general. Using the spread lemma (Lemma \ref{spread}), the same is then true for {\em every\/} $b\in B$, including $b$ parameterizing special Gushel--Mukai fourfolds.
   
      Let us now proceed to analyze all elements in \eqref{list}, with the aim of proving that each element is proportional to $h^3$.
   
   The cycle $\pi_\ast(\xi^2)$ is a generically defined divisor on $X$, hence it must be proportional to $h$. The cycles $\pi_\ast(\xi^3)$ and $b_2$ are generically defined 2-cycles on $X$; using Lemma \ref{inva} below we obtain $\pi_\ast(\xi^3)\in\A^2(X)^+$ and $b_2\in\A^2(X)^+$ provided $X=X_b$ where $b\in B^\prime$ corresponds to a special Gushel--Mukai fourfold. In that case,
   using the easy part of Proposition \ref{AZ} we find
    \[  \QQ[\pi_\ast(\xi^3)\cdot h ] = \QQ[ b_2\cdot h] = \QQ[h^3]\ \ \ \hbox{in}\ \A^3(X)\ .\]
    Finally, using the projective bundle formula we can write
     \begin{equation}\label{ef} \xi^2 = \pi^\ast(e) + \pi^\ast(f)\cdot \xi  + \omega\ \ \ \hbox{in}\ \A^2(F(Y))\ ,\end{equation}
     where $e, f \in\GDA^\ast_{\MM_{GM}}(X)$ and $\omega\in \A^2_{\rho\sigma}(F(Y))$. But then
     \[  \begin{split} \pi_\ast(\xi^4)&= \pi_\ast\Bigl(  \pi^\ast(e)\xi^2 + \pi^\ast(f) \xi^3\Bigr) \\
                                                   &= e\cdot \pi_\ast(\xi^2) + f\cdot \pi_\ast(\xi^3) \\ 
                                                   \end{split}\]
                                                   The element $f\in\GDA^1_{\MM_{GM}}(X)$ is a generically defined divisor, hence it must be proportional to $h$.
                                               Using Lemma \ref{inva} once more we find that $e\in \A^2(X)^+$ provided $X=X_b$ where $b\in B^\prime$ corresponds to a special Gushel--Mukai fourfold. Then, again using Proposition \ref{AZ}(\rom1)
   we conclude that in this case we have
       \[ \pi_\ast(\xi^4)\ \ \in \QQ[h^3]. \]
   We have ascertained that all elements in the list \eqref{list} are proportional to $h^3$ provided $X$ is a fiber over a special Gushel--Mukai fourfold, and so in this case we find
     \[  \GDA^3_B(X)=\QQ[h^3]\ .\]   
     
     This concludes the proof: indeed, for any given $X=X_b$ where $b \in B^\prime$, we have an inclusion
       \begin{equation}\label{inter}  \GDA^i_{\MM_{EPW}}(X) \   \subset\       {\displaystyle {\bigcap}_{ b\in    \nu^{-1}(m)}} \GDA^i_{\MM_{GM}}(X_b)    \end{equation}
       (where the intersection takes place after identifying $\A^\ast(X_b)$ with $\A^\ast(X)$ via the isomorphism $X_b\cong X$). Since the fiber $\nu^{-1}(m)$ always contains special Gushel--Mukai fourfolds, 
       and there is an inclusion $\GDA^i_{\MM_{GM}}(X_b)\subset \GDA^i_B(X_b)$, we conclude that
       \[      \GDA^3_{\MM_{EPW}}(X) = \QQ[h^3]\ .\]                       
\end{proof}

\begin{lemma}\label{inva} 
Let $X=X_b$, where $b\in B^\prime$ corresponds to a special Gushel--Mukai fourfold. We have an inclusion
  \[  \GDA^i_{B^\prime}(X)\ \subset\ \A^i(X)^+\ \ \ \forall i\ .\]
\end{lemma}

\begin{proof} Let us prove this for $i=2$. For an element $a\in \A^2(X)$ that is generically defined, its cohomology class must be a linear combination of $c_2(X)$ and $h^2$. That is, the element
  \[ a^\prime:= a - ( \gamma c_2(X) + \lambda h^2) \ \ \ \in \GDA^2_{B^\prime}(X) \]
  is homologically trivial, for some $\gamma, \lambda\in\QQ$. But then $a^\prime$ is in $\A^\ast(X)^+$ by Corollary \ref{+}. Since $c_2(X)$ and $h^2$ are both in $\A^\ast(X)^+$, it follows that
  also $a$ is in $\A^\ast(X)^+$.
  
  The same argument works for $i=3$ and $i= 4$, the only difference being that one uses $h^3$ resp. $h^4$ instead of the two classes $c_2(X), h^2$.
  \end{proof}

\subsection{Proof in codimension 4}

\begin{proof}(of Theorem \ref{main} for $i=4$) 
Let $a\in \GDA^4_{B}(X)$. Then $a$ is proportional to $\pi_\ast (\pi^\ast(a)\cdot \xi)$ in $\A^4(X)$.
Assuming $X=X_b$ where $b\in B$ is very general, one can use Proposition \ref{3rd} and write
  \[   \pi^\ast(a)\ \in\  \Bigl\langle  \pi^\ast(h), \pi^\ast(b_2), \xi\Bigr\rangle + \A^4_{\rho\sigma}(F(Y))\ .\]
  Using the projection formula, this implies
  \begin{equation}\label{proj}  \pi_\ast (\pi^\ast(a)\cdot \xi) \ \in\ \GDA^2_B(X)\cdot \GDA^2_B(X) + \GDA^3_B(X)\cdot h + \pi_\ast(\xi^5) + \QQ[x_\rho] + \QQ[x_\sigma]\ .\end{equation}
  In view of Lemma \ref{spread}, the equality \eqref{proj} is actually valid for {\em every\/} $b\in B^\prime$, including points $b$ parametrizing special Gushel--Mukai fourfolds.
  
  Let us now assume that $X=X_b$ where $b\in B^\prime$ corresponds to a special Gushel--Mukai fourfold. In that case, generically defined cycles are in $\A^\ast(X)^+$ (Lemma \ref{inva}) and so
   \[   \GDA^2_B(X)\cdot \GDA^2_B(X)\ \subset\  \A^2(X)^+\cdot \A^2(X)^+ = \QQ[h^4] \]
   by (the non-trivial part of) Proposition \ref{AZ}. Likewise,
   \[    \GDA^3_B(X)\cdot h \ \subset \ \A^3(X)^+\cdot h = \QQ[h^4]\ ,\]
   by (the easy part of) Proposition \ref{AZ}.  
   
   As for the term $\pi_\ast(\xi^5)$, let us write $\xi^2=  \pi^\ast(e) + \pi^\ast(f)\cdot \xi  + \omega$ as in \eqref{ef}.
   Then we obtain
     \[     \begin{split} \pi_\ast(\xi^5)&= \pi_\ast\Bigl(  \pi^\ast(e)\xi^3 + \pi^\ast(f) \xi^4  + \omega\cdot \xi^3\Bigr) \\
                                                   &= e\cdot \pi_\ast(\xi^3) + f\cdot \pi_\ast(\xi^4) + m_1 x_\rho + m_2 x_\sigma\ ,  \\ 
                                                   \end{split}\]
                                                   for $m_1, m_2\in\QQ$. By the same reasoning as above, the first two terms are proportional to $h^4$ provided $X=X_b$ where $b$ corresponds to a 
                                                   special Gushel--Mukai fourfold.
                                                   Equality \eqref{proj} now simplifies to
                           \[          \pi_\ast (\pi^\ast(a)\cdot \xi) \ \in\ \QQ[h^4] + \QQ[x_\rho] + \QQ[x_\sigma]\    .\]
                  Finally, by letting $b$ vary in a fiber of $\nu$ (i.e. taking different period partners of a given Gushel--Mukai fourfold), the Pl\"ucker point moves all over $X$. In particular, it is known that when $b\in\MM_{GM}$ corresponds to a special Gushel--Mukai fourfold, the Pl\"ucker point lies in the surface $\hbox{Sing} Z$ (cf. \cite[Section 2.2]{DK2}), which means that the points $x_\rho$ and $x_\sigma$ are in the locus $S\subset X$ of fixed points of the involution $\iota$. Since this locus $S$ is a constant cycle surface representing $h^4$ (Theorem \ref{cc}), we find
                  \[ \GDA^4_{B}(X) =\QQ[h^4] \]
                  for any $X=X_b$ such that $b$ parametrizes a special Gushel--Mukai fourfold.     
                  
                  In view of the inclusion \eqref{inter}, this implies in particular
  \[ \GDA^4_{\MM_{EPW}}(X)=\QQ[h^4]\ .\]
                                 \end{proof}

\subsection{Concluding remarks}

\begin{remark} The elimination of $d_3$ using
Claims \ref{d3} and \ref{d32} is only needed for the codimension 3 part of the proof. That is, for codimension 4 the proof can be simplified by avoiding these two claims.
\end{remark}

\begin{remark}\label{strong} The above proof actually gives something slightly stronger than Theorem \ref{main}: we have obtained that
   \[ \GDA^i_{\MM_{GM}}(X) = \QQ[h^i] \ \ \hbox{for\ }i>2\]
   for any fiber $X$ over a point $b\in\MM_{GM}$ representing a special Gushel--Mukai fourfold.
\end{remark}

\begin{remark}\label{diff} As we have seen in the above proof, we have
 \[ \GDA^4_{\MM_{EPW}}(X) =\QQ[h^4]\ ,\]
 whereas
  \[ \GDA^4_{\MM_{GM}}(X)=  \QQ[h^4] + \QQ[x_\sigma] + \QQ[x_\rho]\ .\]
This subspace $\GDA^4_{\MM_{GM}}(X)$ is in general at least two-dimensional. Indeed, let us fix a double EPW sextic $X$ and consider the 4-dimensional locus in $\MM_{GM}$ corresponding to $X$ (this locus parametrizes Gushel--Mukai fourfolds that are period partners).
Assuming $x_\sigma$ (or $x_\rho$) were always proportional to $h^4$ over this 4-dimensional locus, its image in the
EPW sextic $Z\subset\PP^5$ would give the same class in $\A^4(Z)$ for all period partners $Y$ associated to $X$. But we have seen that this image is the Pl\"ucker point which moves all over $Z$ and so we would have $\A^4(Z)=\QQ$, which is absurd.

We thus find that (for an appropriate choice of fiber $X$ in the family $\XX\to\MM_{GM}$) there is a strict inclusion
   \begin{equation}\label{strict}   \GDA^4_{\MM_{EPW}}(X) \ \subsetneqq\ \GDA^4_{\MM_{GM}}(X)\ ,\end{equation}
   as claimed in the introduction.
     \end{remark}   
          
 \begin{remark} Interestingly, the strict inclusion \eqref{strict} disappears when one works with Gushel--Mukai sixfolds instead of Gushel--Mukai fourfolds. Indeed, let $\MM_{GM6}$ be the moduli space of Gushel--Mukai sixfolds. The morphism
    \[  \MM_{GM6}\ \to\ \MM_{EPW} \]
    is a fibration with very general fiber isomorphic to $(\PP^5\setminus Z)/G$ where $Z$ is an EPW sextic and $G$ a finite group \cite[Corollary 6.3]{DK3}, and so for $X$ very general there is equality
    \[   \GDA^\ast_{\MM_{EPW}}(X) = \GDA^\ast_{\MM_{GM6}}(X) \ .\]
 
 For this reason, to settle the remaining case of codimension 2, it is potentially easier to work with Gushel--Mukai sixfolds rather than fourfolds. The analogue of the Iliev--Manivel construction exists: for the general Gushel--Mukai sixfold, the Hilbert scheme of quadric surfaces is smooth and is almost a $\PP^3$-fibration over the corresponding double EPW sextic \cite[Theorem 7.15]{DK5}. It remains to understand the Hilbert scheme of quadric surfaces in $C\Gr(2,5)$: is it spherical ? what are the generators of the Chow ring ?
  \end{remark}    
     	
\begin{remark}\label{GDA2} I have not succeeded in proving that $\GDA^2_{\MM_{EPW}}(X)$ injects into cohomology. In view of Corollary \ref{+}, one is reduced to considering $\GDA^2_{\MM_{EPW}}(X)^+$ (i.e. generically defined cycles on the EPW sextic $Z=X/\langle\iota\rangle$). To do this, it remains to prove that the classes $b_2$ and $\pi_\ast(\xi^3)$ are in the linear span of $c_2$ and $h^2$.

Note that conjecturally $\A^2_{hom}(Z)=0$ (this conjecturally holds for any hypersurface in $\PP^5$). However, this seems impossibly difficult to prove. Perhaps it is easier to prove that 
  \[ \GDA^2_{\MM_{EPW}}(Z)\cap \A^2_{hom}(Z)=0\ \ \  ? \]
\end{remark}

	\section{Consequences}
	
		\subsection{Ferretti's result}
	
	\begin{corollary}\label{corFer} Let $X$ be a double EPW sextic of Picard number 1. The Beauville--Voisin conjecture is true for $X$, i.e. the composition
	  \[ \bigl\langle \A^1(X), c_j(X)\bigr\rangle\ \subset\ \A^\ast(X)\ \to\ H^\ast(X,\QQ) \]
	  is injective.
	\end{corollary}
	
	\begin{proof} In codimension 2, the result holds because intersections of divisors are linearly independent of $c_2(X)$ in cohomology \cite{Bogo}. In codimension $>2$, the result is a special case of Theorem \ref{main}.
	\end{proof}
	
	In \cite{71}, I proved the Beauville--Voisin conjecture for all double EPW sextics. However, the proof in \cite{71} uses Ferretti's result in several places. The proof of Corollary \ref{corFer} given here is independent of Ferretti's work.

	\subsection{Beauville--Voisin--Franchetta conjecture} In \cite{LV9}, we combined the Beauville--Voisin conjecture and the generalized Franchetta conjecture into the ``Beauville--Voisin--Franchetta conjecture''. We can now verify this conjecture for double EPW sextics in codimension $>2$:
	
	\begin{corollary}\label{corbvf} Let $X$ be a double EPW sextic. The cycle class map induces an injective map
	\[  \Bigl\langle \GDA^\ast_{\MM_{EPW}}(X), \A^1(X),  \A^2(X)^+\Bigr\rangle \cap \A^i(X)\ \hookrightarrow\ H^{2i}(X,\QQ)\ \ \ \hbox{for\ $i>2$\ .}\]
	\end{corollary}
	
	\begin{proof} Theorem \ref{main} and its proof yield an inclusion
	  \[   \GDA^\ast_{\MM_{EPW}}(X)\ \subset\ \A^2(X)^+\oplus \bigl\langle h\bigr\rangle \]
	  (where $\A^\ast(X)^+$ refers to the $+1$ eigenspace for the covering involution, and $h\in \A^1(X)$ is the primitive polarization).
	  Thus, the corollary follows from the result of \cite{71} that the cycle class map induces injections
	  \[  \Bigl\langle \A^2(X)^+, \A^1(X), c_j(X)\Bigr\rangle \cap \A^i(X)\ \hookrightarrow\ H^{2i}(X,\QQ)\ \ \ \hbox{for\ $i>2$\ .}\]	
	  \end{proof}
	  
	  \subsection{A non-trivial cycle on $Y\times Y$.}

	  \begin{lemma}\label{ck} Let $Y$ be a Gushel--Mukai variety of dimension $n$. Let $h\in\A^1(Y)$ be the primitive polarization, and let $c_2:=c_2(Q)\vert_Y\in\A^2(Y)$ the restriction of the pullback to $C\Gr(2,5)$ of the second Chern class of the universal quotient bundle on the Grassmannian $\Gr(2,5)$.
	  
	  	  There exists a Chow--K\"unneth decomposition $\{\pi^i_Y\}\in\A^n(Y\times Y)$ with the following properties:
		  
		  \begin{enumerate}
		  
		    \item we have
		     \[   \pi^i_Y\ \ \in\ \bigl\langle (p_i)^\ast(h), (p_i)^\ast(c_2)\bigr\rangle\ \ \ \forall i\not= n \] 
		  (in particular, all the
		  $\pi^i_Y$ are generically defined with respect to the moduli space of Gushel--Mukai $n$-folds);
		  
		  \item if $n$ is even, there is a further decomposition
		    \[ \pi^n_Y= \pi^{n,alg}_Y +\pi^{n,van}_Y\ \ \hbox{in}\ \A^n(Y\times Y)\ ,\]
		    where $\pi^{n,alg}_Y$ is a projector on $\im\bigl(H^n(\Gr(2,5),\QQ)\to H^n(Y,\QQ)\bigr)$, and $ \pi^{n,alg}_Y, \pi^{n,van}_Y	$ are generically defined
		    (with respect to the moduli space of Gushel--Mukai $n$-folds).
		    \end{enumerate}
	    \end{lemma}
	    
	    \begin{proof} This is a standard construction, cf. for instance \cite[Section 4]{Pet}.
	        \end{proof}
	  	  
	  \begin{definition} Let $Y$ be a Gushel--Mukai variety of dimension $n$. We define a cycle class
	    \[   \Upsilon_Y:= \pi^{n,van}_Y\cdot (p_1)^\ast(c_2) \ \ \in\ \A^{n+2}(Y\times Y)\ .\]	
	        \end{definition}

	     \begin{remark} It is readily checked that the class $\Upsilon_Y$ is homologically trivial. (Indeed, the correspondence $\Upsilon_Y$ acts on cohomology by sending the vanishing cohomology 
	     $H^n_{van}(Y,\QQ)$ to $H^n_{van}(Y,\QQ)\cup c_2$, which is zero as can be seen using weak Lefschetz and the projection formula.)     
	     
	     The class $\Upsilon_Y$ is known to be zero in $\A^{n+2}(Y\times Y)$ for all Gushel--Mukai fivefolds \cite[Proof of Proposition 3.3]{46}  and for special 
	     Gushel--Mukai threefolds \cite[Lemma 4.4]{67}.
	     
	     Also, it is readily seen that the class $\Upsilon_Y$ is algebraically trivial for all Gushel--Mukai fourfolds and sixfolds (cf. the proof of Proposition \ref{francheY}).
	     	     \end{remark}

	 The vanishing of $\Upsilon_Y$ is key to the Franchetta property for $Y\times Y$:
	 
	 \begin{lemma}\label{key} Let $\YY\to B$ be the universal family of Gushel--Mukai varieties of dimension $n\in\{4,6\}$, where $B$ is the parameter space as in \eqref{B}. Let $Y=Y_b, b\in B$ be a fiber.
	 
	 \noindent
	 (\rom1) for $n=4$, the cycle class map induces injective maps  
	   \[   \GDA^\ast_B(Y\times Y)\ \to\ H^\ast(Y\times Y,\QQ) \]
	     if and only if $\Psi_Y=0$ in $\A^3(Y)$ and $\Upsilon_Y=0$ in $\A^{6}(Y\times Y)$.
	 
	    \noindent
	   (\rom2) for $n=6$, the cycle class map induces injective maps  
	   \[   \GDA^\ast_B(Y\times Y)\ \to\ H^\ast(Y\times Y,\QQ) \]
	     if and only if $\Upsilon_Y=0$ in $\A^{8}(Y\times Y)$.
	  \end{lemma}
	  
	  \begin{proof} 
	  
	  \noindent
	  (\rom1) As we have already seen (Remark \ref{Psi}), $GDA^\ast_B(Y)$ injects into cohomology if and only if $\Psi_Y=0$. As for $Y\times Y$, equality \eqref{GDAYY} combined with Lemma \ref{h} below and the vanishing $\Upsilon_Y=0$, gives an equality
	    \[ \GDA^\ast_B(Y\times Y)=    \Bigl\langle  (p_i)^\ast(h), (p_i)^\ast(c_2) \Bigr\rangle \oplus \QQ[\Delta_Y]\ .\]
        As noted previously, the cohomology class of $\Delta_Y$ is linearly independent from the decomposable classes, and so this proves (\rom1).
        
        \noindent
        (\rom2) This is proven similarly to (\rom1), with the difference that $\Psi_Y$ is not involved because we know the Franchetta property for the universal family $\YY\to B$ of Gushel--Mukai sixfolds
        (Lemma \ref{FrY}).
        	  \end{proof}

\begin{lemma}\label{h} Let $Y$ be a Gushel--Mukai fourfold or sixfold, and let $h\in\A^1(Y)$ be the polarization, Then
  \[ \Delta_Y\cdot (p_i)^\ast(h)\ \ \in\    \Bigl\langle  (p_i)^\ast(h), (p_i)^\ast(c_2) \Bigr\rangle\ .\]
\end{lemma}	

\begin{proof} 
Let us do the case $\dim Y=4$ (the case of sixfolds is similar but easier). By virtue of the spread lemma, it suffices to prove this for the (very) general Gushel--Mukai fourfold, and so we may suppose
  \[ Y= Y^\prime\cap Q\ \ \subset \Gr(2,5)\ ,\]
  where $Y^\prime\subset\Gr(2,5)$ is a smooth hyperplane section. Then
    \[  \Delta_Y\cdot (p_i)^\ast(h) =  {1\over 2} \Delta_{Y^\prime}\vert_{Y\times Y}\ .\]
    But we know that $Y^\prime$ has trivial Chow groups (this is a special case of \cite[Theorem 3.17]{PG}, or of \cite[Theorem 3.1]{hyp},
    or alternatively can be obtained from the fact that the derived category of $Y^\prime$ has a full exceptional collection \cite[Section 6.1]{Ku}), and so the diagonal of $Y^\prime$ can be expressed in terms of $h$ and $c_2$.  
    \end{proof}

	 We can now prove the corollary stated in the introduction, about the failure of the Franchetta property for the square of Gushel--Mukai fourfolds:
	  
	  \begin{corollary}\label{cor4} Let $Y$ be a very general Gushel--Mukai fourfold.
	      The class 
	        \[ \Sigma_Y:= \Upsilon_Y+ (p_1)^\ast (\Psi_Y)\cdot (p_2)^\ast(h^3)\ \ \in \A^6(Y\times Y) \]
	        is non-zero and algebraically trivial.
	      \end{corollary}	  
	      
	      \begin{proof} 
	      Let us assume by contradiction that $\Sigma_Y$ is zero. Since $(p_1)_\ast(\Sigma_Y\cdot (p_2)^\ast(h))=10 \Psi_Y$ it follows that also $\Psi_Y\in\A^3(Y)$ is zero.
	     From the definition of $\Sigma_Y$ we see that this would imply that also $\Upsilon_Y\in\A^6(Y\times Y)=0$. 
	       Then by Lemma \ref{key}, we deduce that the Franchetta property holds for $Y\times Y$, with respect to the base $B$. Then the B\"ulles motivic relation (Theorem
	      \ref{bul}) would in turn imply the Franchetta property for the universal family of double EPW sextics $\XX\to B$. But this is absurd; we have already seen (Remark \ref{diff}) that the Franchetta property over ($\MM_{GM}$ and hence over) $B$  fails for zero-cycles.
	               \end{proof}

\subsection{No MCK for $Y$}

\begin{corollary}\label{nomck4} Let $Y$ be a very general Gushel--Mukai fourfold. Let $\{\pi^j_Y\}$ be a Chow--K\"unneth decomposition that is generically defined, with respect to $\MM_{GM}$. Then
$\{\pi^j_Y\}$ is {\em not\/} multiplicative.
\end{corollary}

\begin{proof} Using the Franchettina property for $Y\times Y$ (Proposition \ref{francheY}), we find that $\{\pi^j_Y\}$ is algebraically equivalent to the ``canonical CK decomposition'' given by Lemma \ref{ck}. Applying Voisin--Voevodsky nilpotence \cite{Voe}, \cite{V2}, it follows that $\{\pi^j_Y\}$ is conjugate to the canonical CK decomposition, and so in particular
  \begin{equation}\label{one}   h^j(Y):=(Y,\pi^j_Y,0)= \bigoplus \one(-j/2)\ \ \ \hbox{for\ all\ } j\not=4\ . \end{equation}

Let us assume that $\{\pi^j_Y\}$ is multiplicative; this formally implies that 
    \[  \pi^j_Y\ \ \in\ \A^4_{(0)}(Y\times Y) \ \ \hbox{for\ all\ $j$\ ,}\]
    with respect to the product MCK decomposition for $Y\times Y$.
Since $\A^i_{hom}(Y)=0$ for $i\not=3$  we have $\A^i(Y)=\A^i_{(0)}(Y)$ for $i\not=3$, and so in particular $h\in\A^1_{(0)}(Y)$ and $c_2\in\A^2_{(0)}(Y)$. 
Multiplicativity then implies that
  \[  \Psi_Y:= c_2\cdot h - \alpha h^3\ \ \in\ \A^3_{(0)}(Y)\ .\]
  But $\A^3_{(0)}(Y)$ is known to inject into cohomology (indeed, $h^6(Y)=\one(-3)$ and so $\A^3_{(0)}(Y)=\A^3(h^6(Y))=\QQ$), hence
  \[ \Psi_Y=0\ \ \ \hbox{in}\ \A^3(Y)\ .\]

Next, we remark that
the projector $\pi^{4,alg}_Y$, which is built from $h$ and $c_2$ (cf. Lemma \ref{ck}), is in $\A^4_{(0)}(Y\times Y) $. Thus,
  \[   \pi^{4,van}_Y:= \pi^4_Y - \pi^{4,alg}_Y\ \ \in\ \A^4_{(0)}(Y\times Y)\ ,\]\ 
  and hence also
  \[   \Upsilon_Y:= \pi^{4,van}_Y\cdot (p_1)^\ast(c_2)\ \ \in   \A^{6}_{(0)}(Y\times Y)\ .\]  
  
  But then in view of Lemma \ref{in} below, we would have
  \[   \Upsilon_Y= 0 \ \ \  \hbox{in}\   \A^{6}_{}(Y\times Y)\ ,\]    
  which is in flagrant contradiction with Corollary \ref{cor4}.
  
  Here we have used:
  
  \begin{lemma}\label{in} Let $Y$ be a Gushel--Mukai variety of dimension $n\in\{4,6\}$. Assume $\{\pi^j_Y\}$ is an MCK decomposition
   that is generically defined,
  and $Y\times Y$ is given the product MCK decomposition. The cycle class map induces injections
    \[   \A^i_{(0)}(Y\times Y)\cap \GDA^i(Y\times Y)\ \hookrightarrow\ H^{2i}(Y\times Y,\QQ)\ \ \hbox{for\ all\ $i\not= n$\ .} \]
    \end{lemma}
     
  To prove the lemma, we note that
    \[  \begin{split} \A^i_{(0)}(Y\times Y) &= (\pi^{2i}_{Y\times Y})_\ast \A^i(Y\times Y)\\
                                                           & (\sum_{r+s=2i} \pi^r_Y\times\pi^s_Y)_\ast \A^i(Y\times Y)\\
                                                           & ( \sum_{\buildrel r+s=2i,\over {\scriptscriptstyle (r,s)\not=(n,n)}} \pi^r_Y\times\pi^s_Y)_\ast \A^i(Y\times Y)\ \\
                                                           \end{split}\]
                                   (where in the last step we have used that $i\not=n$).
         
         Now we note that the CK decomposition $\{\pi^i_Y\}$, being generically defined by assumption, has the property \eqref{one} (for $n=4$, this was proven above; the same argument applies for $n=6$).        
                 Using \eqref{one}, it follows that there is a correspondence-induced injection
                 \[     \A^i_{(0)}(Y\times Y)  \ \cong\        \A^i\bigl(     \sum_{\buildrel r+s=2i,\over {\scriptscriptstyle (r,s)\not=(n,n)}}                  h^r(Y)\otimes h^s(Y)\bigr)       \ \hookrightarrow\ \bigoplus 
                 \A^\ast(Y)    \ .\]
                 This injection sends generically defined cycles to generically defined cycles (because $\{\pi^j_Y\}$, and hence the isomorphism \eqref{one}, is generically defined).
                    Moreover, this injection (being induced by a correspondence) is compatible with cycle class maps, and so the lemma follows from the Franchetta property for $Y$ (the Franchetta property holds for $Y$ because $\dim Y=6$ or because $\Psi_Y=0$, cf. Remark \ref{Psi}).                                   
                                                           \end{proof}

\begin{remark} In Corollary \ref{nomck4}, the hypothesis that the CK decomposition is generically defined was used only to prove Lemma \ref{in}. 
Assuming the Gushel--Mukai fourfold $Y$ has Picard number 1 and is Kimura-finite (i.e. the motive of $Y$ is finite-dimensional in the sense of \cite{Kim}), the CK decompositions for $Y$ are unique up to isomorphism, and property
\eqref{one} is certain to hold. Assuming $\{\pi^i_Y\}$ is an MCK decomposition, we have $\A^3_{(0)}(Y)=\QQ[h^3]$ and so the projector $\pi^6_Y$ must be of the form 
  \[ \pi^6_Y= {1\over 10} h\times h^3\ \ \ \hbox{in}\ \A^4(Y\times Y)\ .\]
  Again assuming $\{\pi^i_Y\}$ is MCK, we have $\A^4_{(0)}(Y)=\QQ[h^4]$ and so we must have
    \[ \pi^8_Y = {1\over 10} Y\times h^4\ \ \ \hbox{in}\ \A^4(Y\times Y)\ .\]
    Since any MCK decomposition is self-dual \cite[Section 6]{FV}, this completely determines $\{\pi^i_Y\}$, and shows $\{\pi^i_Y\}$ is the ``canonical'' CK decomposition which is generically defined.

That is, if one believes in Kimura's conjecture (``all varieties are Kimura-finite''), one may conclude that the very general Gushel--Mukai fourfold does not have any MCK decomposition.
\end{remark}

\begin{remark} As we have seen (Remark \ref{strong}), for $X=X_b$ where $b\in\MM_{GM}$ corresponds to a special Gushel--Mukai fourfold, we have
  \[ \GDA^i_{\MM_{GM}}(X) = \QQ[h^i]\ \ \ \forall i\not=2\ .\]
  This means that for special Gushel--Mukai fourfolds, the obstruction to having an MCK that was exploited above disappears. It thus remains possible that special Gushel--Mukai fourfolds have an MCK.
  This is made more precise in the following Proposition.
\end{remark}

\begin{proposition}\label{only} Let $Y$ be a Gushel--Mukai sixfold, or a special Gushel--Mukai fourfold. The ``canonical'' Chow--K\"unneth decomposition for $Y$ of Lemma \ref{ck} is MCK if and only if the class $\Upsilon_Y\in\A^{n+2}(Y\times Y)$ vanishes.
\end{proposition}

\begin{proof} We have already seen (in the proof of Corollary \ref{nomck4}) that the MCK decomposition forces the vanishing $\Upsilon_Y=0$ for Gushel--Mukai fourfolds; the argument for sixfolds is entirely similar.

For the converse implication, it suffices to observe that the projector $\pi_Y^{n,van}$ coincides with $\Delta_Y^-$, the projector on the anti-invariant part with respect to the double cover involution on $Y$. This implies the vanishing
  \[  \pi_Y^{n,van}\circ \Delta_Y^{sm} \circ ( \pi_Y^{n,van}\times  \pi_Y^{n,van}) =0\ \ \hbox{in}\ \A^{2n}(Y^3) \]
  for trivial reasons. Because all projectors different from $\pi_Y^{n,van}$ are decomposable, to check the MCK condition for $\{\pi_Y^i\}$ it suffices to check the Franchetta property for $Y\times Y$. As we have already seen
  (Lemma \ref{key}), this is equivalent to the vanishing of $\Upsilon_Y$.  
   \end{proof}

	\vskip1cm
	\begin{nonumberingt} I am very grateful to Michele Bolognesi, Lie Fu, Sasha Kuznetsov, Laurent Manivel and Charles Vial for numerous instructive conversations (some of them recent and some many moons ago).
	
	Thanks to Len for his moving interpretation of Chopin Op. 67 no. 2.
		\end{nonumberingt}

\end{document}